\documentclass[hidelinks]{siamart251216}
\usepackage{amssymb,latexsym,graphicx,etoolbox,adjustbox}
\usepackage[numbers,sort&compress]{natbib}
\usepackage{xcolor}

\newcommand{\gf}{{\mathbb{F}}}

\newcommand{\nv}[1]{{\color{black}#1}}

\newsiamremark{example}{Example}
\newsiamremark{remark}{Remark}
\AtBeginEnvironment{table}{\setlength{\tabcolsep}{3pt}\small}
\BeforeBeginEnvironment{tabular}{\begin{adjustbox}{max width=\linewidth}}
\AfterEndEnvironment{tabular}{\end{adjustbox}}
\AtBeginEnvironment{proof}{\sloppy}

\headers{Differential Spectrum of Ternary Power Functions}{Haode Yan, Chunming Tang and Zhengchun Zhou}
\hypersetup{pdftitle={A Family of Differentially 4-Uniform Ternary Power Permutations},pdfauthor={Haode Yan, Chunming Tang, and Zhengchun Zhou}}

\title{A Family of Differentially 4-Uniform Ternary Power Permutations}
\author{Haode Yan\thanks{School of Science, Harbin Institute of Technology, Shenzhen, 518055, China (\email{yanhd@hit.edu.cn}).}
\and Chunming Tang\thanks{School of Information Science and Technology, Southwest Jiaotong University, Chengdu, China (\email{tangchunmingmath@163.com}, \email{zzc@swjtu.edu.cn}). Chunming Tang is the corresponding author.}
\and Zhengchun Zhou\footnotemark[2]
}

\begin{document}
\maketitle
	\begin{abstract}
The differential spectrum of a function over a finite field records the
distribution of the entries of its difference distribution table and
refines the differential uniformity, the classical measure of resistance
to differential cryptanalysis. In most cases, the differential spectrum of a given function is hard
to compute, and even determining its differential uniformity can be
difficult. In this paper, we determine the differential spectra of two families
of ternary power functions over $\gf_{3^n}$ for every positive odd
integer $n$. We first study the power function $x^d$, where $d$ is
even and $2d\equiv\frac{3^{n+1}-1}{4}\pmod{3^n-1}$. This function is
perfect nonlinear (PN) for $n=1,3$ and almost perfect nonlinear (APN) for $n\geq 5$; this gives a new proof of
Leducq's result that the upper bound $2$ of Dobbertin et al.\ is attained,
and refines it into the complete differential spectrum. Moreover, we show that the
function $x^e$, where $e=\frac{3^n+7}{2}${, which is the compositional
inverse of $x^{d+(3^n-1)/2}$}, is a power permutation with
differential uniformity $3$ for $n=1,3$ and $4$ for $n\geq 5$; by
Dempwolff's criterion, it is CCZ-inequivalent to the known families of differentially $4$-uniform ternary power
permutations for $n\geq 5$, which yields a new family of
differentially $4$-uniform ternary power permutations. We use quadratic character sums to count solutions to the systems of
equations that arise in computing the differential spectra. Both spectra
are expressed through a single quadratic character sum, which is
attached to the elliptic curve $y^2=x(x^2+x-1)$ over $\gf_3$ and is
evaluated explicitly.


	\end{abstract}
	
	
	
	\section{Introduction}

Let $\gf_q$ be the finite field with $q=p^n$ elements, where $p$
is prime and $n$ is a positive integer. Let $\gf_q^*$ denote its
multiplicative group. Every function from $\gf_q$ to itself can
be represented by a polynomial in $\gf_q[x]$. A polynomial
$F\in\gf_q[x]$ is called a permutation polynomial (PP) over
$\gf_q$ if the map $x\mapsto F(x)$ is a permutation of $\gf_q$. In cryptography, permutation polynomials can be used to construct
invertible substitution boxes. This motivates the search for
infinite families of permutation polynomials with good
cryptographic properties.
\nv{Among them, \emph{power permutations} $x\mapsto x^d$ are particularly attractive: their algebraic structure makes many cryptographic invariants accessible to exact computation, and they are cheap to implement.}

When $p=2$, $F$ can be viewed as a vectorial Boolean function.
Such functions can serve as substitution boxes (S-boxes), which
provide nonlinearity in block ciphers. Resistance to differential
cryptanalysis, introduced by Biham and Shamir~\cite{BS}, is an
important criterion in S-box design. \nv{When $p$ is odd, functions over $\gf_{p^n}$ are not only natural analogues of vectorial Boolean functions, but are also of independent interest: planar (that is, perfect nonlinear) functions in odd characteristic are closely connected with finite projective planes, commutative semifields and optimal codes, and they simply do not exist in characteristic~$2$.} To quantify the resistance of a function $F$ to differential
cryptanalysis, Nyberg~\cite{Nyberg93} introduced the notion of
differential uniformity at EUROCRYPT'93. This quantity is defined
in terms of the difference distribution table (DDT) of $F$.
For $a,b\in\gf_q$, the $(a,b)$-entry of the DDT of $F$ is
\[
\delta_F(a,b)=\bigl|\{x\in\gf_q:F(x+a)-F(x)=b\}\bigr|,
\]
where $|S|$ denotes the cardinality of the set $S$.
The differential uniformity of $F$, denoted by $\Delta_F$, is the
largest DDT entry over all nonzero input differences and all output
differences. That is,
\[
\Delta_F=\max\bigl\{\delta_F(a,b):a\in\gf_q^*,\ b\in\gf_q\bigr\}.
\]
For an S-box $F$, the smaller the value $\Delta_F$ is, the better the contribution of $ F $ to the resistance against differential attack. $F$ is said to be a \emph{perfect nonlinear} (PN for short) function if $\Delta_{F}=1$. \nv{(In characteristic $2$, every entry $\delta_F(a,b)$ is even, since $x$ and $x+a$ are simultaneously solutions of $F(x+a)-F(x)=b$; hence $\Delta_F\ge2$ there, and PN functions can only exist in odd characteristic.)} \nv{By definition}, when $F$ is PN, $F(x+a)-F(x)$ is a permutation polynomial  over $\gf_q$ for every $a\in\gf_q^*$. \nv{When} $\Delta_F=2$, $F$ is called an \emph{almost perfect nonlinear} (APN for short) function. PN and APN functions play an important role in the theoretical aspects of several domains. \nv{Results} on cryptographic functions with low differential uniformity can be found in \cite{BD,BCHLS,BCL,CarletBook,CM,DO,DOB1,DOB2,HRS,HS,PT,QTLG,QTTL,TCT,TZ,ZHS,ZKW,ZW} and the references therein.

		Power functions with low differential uniformity serve as good candidates for the
	design of S-boxes because of their strong resistance to differential attacks and the usually low implementation cost in hardware. When $F$ is a power function, i.e., $F(x)=x^d$ for an integer $d$, one can easily see that $\delta_F(a,b)=\delta_F(1,{b/{a^d}})$ for all $a\in \gf_{q}^*$ and $b\in \gf_{q}$. This implies that the distribution of entries in each DDT row
	indexed by a nonzero input difference is determined by the values
	of $\delta_F(1,b)$ as $b$ ranges over $\gf_q$. Blondeau, Canteaut, and Charpin~\cite{BCC} defined the differential	spectrum of a power function as follows.
	
	\begin{definition}\label{def1}
		Let $F(x)=x^d$ be a power function over $\gf_{q}$ with differential uniformity $ \Delta_F $. Denote
		\[\omega_i= \big{|} \left\{b\in \gf_{q}: \delta_F(1, b)=i\right\} \big{|} ,\,\,0\leq i\leq \Delta_F.\]
		The differential spectrum of $F$ is defined by the following multi-set
		\[
		DS_F=[\omega_i:0\le i\le\Delta_F].
		\]
	We usually omit entries with $\omega_i=0$ when listing the
	differential spectrum.
	\end{definition} 
Moreover, the frequencies $\omega_i$ satisfy the following two identities
	
	\begin{equation}\label{omegaiomega}
		\sum_{i=0}^{\Delta _{F}}\omega _{i}=\sum_{i=0}^{\Delta _{F}}i\omega _{i}=q,
	\end{equation}
which are shown in \cite{BCC}. \nv{The first identity holds because every $b\in\gf_q$ is counted exactly once, and the second because every $x\in\gf_q$ contributes to exactly one entry of the row, namely $\delta_F(1,b)$ with $b=F(x+1)-F(x)$. Two linear relations are of course not enough to determine the spectrum as soon as $\Delta_F\ge 3$, or even to decide whether $\omega_2>0$ when $\Delta_F\le2$; a third, quadratic, relation is provided by the following lemma\nv{, which is a consequence of \cite[Theorem~10]{HRS}}.}
It plays a key role in determining the differential spectra in this
paper by reducing the computation of the second moment to counting
solutions of a system of equations.
	\begin{lemma}\label{identicalequation}
			Keep the notation introduced in Definition \ref{def1}. Denote by $N_{4}$ the
		number of solutions $(x_{1},x_{2},x_{3},x_{4})\in (\gf_{q})^{4}$ of the equation system
		\begin{equation*}\label{eqnsystem}
			\Bigg\{ \begin{array}{ll}
				{x_1} - {x_2} + {x_3} - {x_4} &= 0\\
				x_1^d - x_2^d + x_3^d - x_4^d &= 0.
			\end{array}
		\end{equation*}
		Then we have 
		\begin{equation}\label{i^2omega}
			\sum_{i=0}^{\Delta _{F}}i^{2}\omega_{i}=\frac{N_{4}-q^2}{q-1}.
		\end{equation}
	\end{lemma}
\nv{The identity \eqref{i^2omega} has a transparent combinatorial meaning. Writing the system as $x_1-x_2=x_4-x_3=:a$ and $x_1^d-x_2^d=x_4^d-x_3^d=:b$, the solutions with $a=0$ are the $q^2$ quadruples with $x_1=x_2$ and $x_3=x_4$, while for each fixed $a\ne0$ the number of solutions is $\sum_{b}\delta_F(a,b)^2=\sum_b\delta_F(1,b)^2$, by the homogeneity of power functions. Hence $N_4=q^2+(q-1)\sum_i i^2\omega_i$. In this way, the second moment of the spectrum is turned into a point count, which is precisely what character sums can handle.}

Determining the differential spectra of power functions over finite fields
of odd characteristic remains challenging, even for functions with low
differential uniformity. Table~\ref{t1} summarizes known results on the differential
spectra of power functions over finite fields of odd characteristic. \nv{The list shows that complete spectra are known only for a rather small number of exponents, and that each new family typically requires a specific, delicate count of solutions of a system of equations. The last two rows of Table~\ref{t1} are the contributions of the present paper.}

		\begin{table}[tbp]
		\renewcommand{\arraystretch}{1.7}
		\caption{Power functions $F(x)=x^d$ over $\gf_{p^n}$ ($p$ odd)
			with known differential spectra}
		\label{t1}
		\centering
		\begin{tabular}{|c|c|c|c|}
			\hline
			$d$ & Conditions & $\Delta_{F}$ & Ref. \\ 
			\hline\hline
			$2\cdot 3^{\frac{n-1}2}+1$ & $p=3$, $n\ge3$ is odd & 4 & \cite{Dobbertin2001}\\
			\hline
			$\frac{p^k+1}2$ & $\gcd(n,k)=\nv{s}$ & $\frac{p^{\nv{s}}-1}2$ or $p^{\nv{s}}+1$ & \cite{CHNC}\\
			\hline
			$\frac{p^n+1}{p^m+1}+\frac{p^n-1}{2}$ & $p\equiv3\pmod4$, $m\mid n$ and $n$ is odd & $\frac{p^m+1}2$  & \cite{CHNC}\\
			\hline
			$d(p^k+1)\equiv 2\pmod {p^n-1}$ & $\gcd(n,k)=\nv{s}$,\ $\frac n{\nv{s}}$ is odd & $\frac{p^{\nv{s}}+1}2$, $\frac{p^{\nv{s}}-1}{2}$ or $p^{\nv{s}}+1$  & \cite{Tian}\\
			\hline
			$p^{2k}-p^k+1$ & $\gcd(n,k)=\nv{s}$,\ $\frac n{\nv{s}}$ is odd & $p^{\nv{s}}+1$ & \cite{Lei2021,Yan}\\
			\hline
			$p^n-3$ & any $n$ & $\leq$5 & \cite{XZLH,YXLHXL}\\
			\hline
			$\frac{5^n-3}2$ & $p=5$, $n\geq 2$ & 4 or 5 & \cite{YL}\\\hline
			$p^m+2$ & $p>3$, $n=2m$ & 2 or 4 & \cite{MXLH}\\
			\hline
			$3^m+2$ & $p=3$, $n=2m$ & $3^m$ & \cite{MXLH}\\
			\hline
			$2p^m-1$ & $n=2m$ & $p^m$ & \cite{YanLiNiho2022}\\
			\hline
			$\frac{p^n+3}2$ & $p\geq 5$, $p^n\equiv1\pmod4$ & 3 & \cite{JLLQ}\\\hline
			$\frac{3^n+3}2$ & $p=3$, $n\ge3$ is odd & 4 & \cite{Jiang2022Boomerang}\\\hline
			$k(p^m-1)$ & $n=2m$, $p^m\ge5$, $\gcd(k,p^m+1)=1$ & $p^m-2$ & \cite{Hu2023LocallyAPN}\\
			\hline

			$\frac{p^n+3}2$ & $p^n\equiv3\pmod4$, $p\neq 3$ & 2 or 4 & \cite{YMT2}\\\hline
$2d\equiv \frac{p^{n}+1}{2} \pmod {p^n-1}$ & $p>3$, $p^n>7$,  $p^n\equiv3\pmod4$, $d$ even & 2 & \cite{TY}\\\hline
			$\frac{p^n-3}2$ & $p^n\equiv3\pmod4$, $p^n>7$ and $p^{n}\ne 27$ & 2 or 3 & \cite{YMT}\\\hline
			$\frac{3^n+5}2$ & $p=3$ & $\frac{3^n+1}4$ or $\frac{3^n+3}4$ & \cite{Yuan2025Differential}\\\hline
			$2d\equiv \frac{3^{n+1}-1}{4} \pmod {3^n-1}$ & $p=3$, $n\ge5$ is odd, $d$ even & 2 & This paper\\\hline
				$\frac{3^n+7}2$ & $p=3$, $n\ge5$ is odd & 4 & This paper\\\hline
		\end{tabular}
	\end{table}
Let $n$ be a positive odd integer. In this paper, we first consider the ternary power
function $F(x)=x^d$ over $\gf_{3^n}$, where
$d=\frac{3^{n+1}-1}{8}$ if $n\equiv 3\pmod{4}$ and
$d=\frac{3^{n+1}-1}{8}+\frac{3^n-1}{2}$ if $n\equiv 1\pmod{4}$.
For odd $n\geq 5$, Dobbertin et al.~\cite{DOB2003} showed that the
differential uniformity of $F$ is at most $2$, and Leducq~\cite{L}
proved that it is exactly $2$. Using quadratic character sums, we
determine the differential spectrum of $F$ for every positive odd $n$.
The spectrum shows that $F$ is PN for $n=1,3$ and gives another proof
that the upper bound of $2$ is attained for odd $n\geq 5$. We also study the power permutation $f(x)=x^e$ over $\gf_{3^n}$, where
$e=\frac{3^n+7}{2}$. Since $ed'\equiv 1\pmod{3^n-1}$ for
$d'=d+\frac{3^n-1}{2}$, the permutation $f$ is the compositional inverse
of $x\mapsto x^{d'}$. We determine the differential spectrum of $f$
for every positive odd $n$. In particular, its differential uniformity
is $3$ for $n=1,3$ and $4$ for odd $n\geq 5$. For odd $n\geq 5$, Dempwolff's criterion~\cite[Theorem~1.1]{D18},
with the correction in~\cite{D22}, shows that $f$ is CCZ-inequivalent
to the known ones\nv{; this is proved in Proposition~\ref{prop:CCZ}, where the precise list of exponents is given}.

\nv{\begin{remark}\label{rem:d-dprime}
The two exponents $d$ and $d'$ are the two solutions of the same congruence. Indeed, the congruence $2x\equiv\frac{3^{n+1}-1}{4}\pmod{3^n-1}$ has exactly two solutions modulo $3^n-1$, which differ by $\frac{3^n-1}{2}$. Since $3^n\equiv3\pmod 4$, the integer $\frac{3^n-1}{2}$ is odd, so exactly one of these two solutions is even; it is $d$, and the other one is $d'=d+\frac{3^n-1}{2}$. Let us check that $d$ is even. If $n\equiv3\pmod4$, then $3^{n+1}=81^{(n+1)/4}$ and $d=\frac{81^{(n+1)/4}-1}{8}=10\sum_{j=0}^{(n+1)/4-1}81^j$ is even. If $n\equiv1\pmod4$, then $3^{n+1}=9\cdot81^{(n-1)/4}$, so $\frac{3^{n+1}-1}{8}=1+9\cdot\frac{81^{(n-1)/4}-1}{8}$ is odd, and $\frac{3^n-1}{2}$ is odd, hence $d$ is even. Moreover, in both cases $4d\equiv\frac{3^{n+1}-1}{2}=\frac{3^n+1}{2}+(3^n-1)\equiv\frac{3^n+1}{2}\pmod{3^n-1}$. Thus $F(x)=x^d$ and $x^{d'}=\chi(x)x^d$ are the two natural power functions attached to this congruence.
\end{remark}

\begin{remark}\label{rem:small-n}
The cases $n=1$ and $n=3$ are degenerate or already known. For $n=1$, $F(x)=x^2$, and $f(x)=x^5=x$ is the identity map of $\gf_3$. For $n=3$, we have $d=10$ and $3d=30\equiv4\pmod{26}$, so $F$ is cyclotomic equivalent to the Dembowski--Ostrom PN monomial $x^{4}=x^{3+1}$; similarly $e=17$ and $3e=51\equiv-1\pmod{26}$, so $f$ is cyclotomic equivalent to the inverse function $x^{3^3-2}$. The new results therefore concern $n\ge5$.
\end{remark}

\paragraph{Relation with previous work} The approach of this paper (the system of Helleseth, Rong and Sandberg, quadratic characters and an elliptic curve sum) follows the framework of~\cite{YMT2,YMT}, where the exponents $\frac{p^n+3}{2}$ and $\frac{p^n-3}{2}$ were treated for $p^n\equiv3\pmod4$. The new ingredient is the exact evaluation of the character sums over the quartic system~\eqref{abc} (Lemmas~\ref{lem:candidate-weight-cancellation}--\ref{lem:elementary-triple-sum}), and in particular the involution $\mu$ of Lemma~\ref{lem:candidate-weight-cancellation} and the reduction to a linearized equation in Lemma~\ref{lem:direct-triple-reduction}; these arguments do not appear in~\cite{YMT2,YMT}. Note also that $e=\frac{3^n-1}{2}+3+1$ has the shape $\frac{p^n-1}{2}+p^k+1$ (here with $k=1$). Felke~\cite{Felke2020} studied the exponent $\frac{3^n-1}{2}+3^{(n+1)/2}+1$ of the same shape for odd $n$, proved that it gives a power permutation of differential uniformity $3$ or $4$, and conjectured the value $4$. For $n=3$ Felke's exponent is cyclotomic equivalent to $e$, but for $n\ge5$ the two families are CCZ-inequivalent (Proposition~\ref{prop:CCZ}), and the differential spectrum of $f$ is determined completely here.}

\nv{\paragraph{Main contributions} Our results can be \nv{summarized} as follows.
\begin{itemize}
\item We determine, in closed form, the differential spectrum of $F(x)=x^d$ for every odd $n$ (Theorem~\ref{differential spectrum}). It is symmetric, $\omega_0=\omega_2$, and it shows that $F$ is PN for $n=1,3$ and APN for $n\ge5$; this gives an independent proof of Leducq's result that the upper bound of Dobbertin et al.\ is attained.
\item We determine the differential spectrum of the power permutation $f(x)=x^{(3^n+7)/2}$ (Theorem~\ref{dsnew}). \nv{The row $\delta_f(1,\cdot)$} contains no entry equal to $1$, exactly one entry equal to $3$, and entries equal to $4$ as soon as $n\ge5$. Since inversion preserves the differential spectrum of a power permutation, the same holds for its inverse $x^{d'}$.
\item On the technical side, we count exactly the solutions of the quartic system $a-b+c=1$, $a^4-b^4-c^4=1$ with prescribed quadratic characters of the coordinates (Theorem~\ref{N1}). The count rests on two involutions of the solution set and on a reduction of the hardest character sum to a linearized equation over $\gf_{3^n}$. All the resulting formulas are expressed through the single integer $\Gamma_{3,n}$, which is attached to an elliptic curve over $\gf_3$.
\end{itemize}}

	The rest of this paper is organized as follows. In Section \ref{A},
	we introduce some basic concepts related to quadratic multiplicative
	characters and character sums. In Section \ref{B}, the required
	character sums and the numbers of solutions of some systems of equations
	are determined. In Section \ref{D}, we investigate the differential
	spectrum of $F$. The differential uniformity and the differential
	spectrum of $f$ are determined in Section \ref{E}. Section \ref{F}
	concludes this paper. \nv{The reader mainly interested in the results may read Section~\ref{A} and then go directly to Sections~\ref{D} and~\ref{E}, taking Theorems~\ref{n_4value} and~\ref{n4new} for granted; Section~\ref{B} contains the technical heart of the paper.}

	\section{\texorpdfstring{\nv{Preliminaries: quadratic character sums and an elliptic curve over $\gf_3$}}{Preliminaries: quadratic character sums and an elliptic curve over F3}}\label{A}
Let $\gf_{p^n}$ be the finite field with $p^n$ elements, where $p$ is an odd prime, and $n$ is a positive integer. Let $\gf_{p^n}^{*}=\gf_{p^n}\setminus\{0\}$. 
This section mainly introduces some basic results on the quadratic multiplicative character sums. Let $\chi$ denote the quadratic character of $\gf_{p^n}$,
extended by $\chi(0)=0$,  i.e.,
\begin{equation*}
	\chi(x)=x^{\frac{p^{n}-1}{2}}=\left\{\begin{array}{ll}
		1, & \hbox{if $x$ is a nonzero square,}\\ 
		0, & \hbox{if $x=0$,}\\
		-1, & \hbox{if $x$ is a nonsquare.}
	\end{array}\right.
\end{equation*}
\nv{\paragraph{Two arithmetic facts used throughout} From Section~\ref{B} on, $p=3$ and $n$ is odd. Then $3^n\equiv3\pmod4$, which has two consequences that are used repeatedly.
\begin{itemize}
\item $\chi(-1)=(-1)^{(3^n-1)/2}=-1$, that is, $-1$ is a nonsquare in $\gf_{3^n}$. In particular, every $y\in\gf_{3^n}^*$ satisfies $\chi\bigl(y/\chi(y)\bigr)=1$.
\item $\gcd(4,3^n-1)=2$. Hence $x\mapsto x^4$ is two-to-one on $\gf_{3^n}^*$, the equation $u^4=t$ with $t\ne0$ has exactly $1+\chi(t)$ solutions, and every nonzero square can be written \emph{uniquely} as $z^4$ with $\chi(z)=1$. Moreover, $x^4$ is a PN function on $\gf_{3^n}$: in characteristic $3$, $(x+a)^4-x^4=a x^3+a^3x+a^4$, and the $\gf_3$-linear map $x\mapsto ax^3+a^3x$ has trivial kernel for $a\ne0$, since $x^2=-a^2$ has no solution.
\end{itemize}
These facts explain why the exponents $d$ and $e$ studied below can be handled through fourth powers.}

Let $\gf_{{p^{n}}}[x]$ be the polynomial ring over $\gf_{{p^{n}}}$. We consider quadratic character sums of the form
	\begin{equation*}
		\sum_{x\in \gf_{{p^{n}}}}\chi(f(x))
	\end{equation*}
	with $f(x)\in \gf_{{p^{n}}}[x]$. The case of $\deg(f(x))=1$ is trivial, and for $\deg(f(x))=2$, the following explicit formula was established in \cite{FF}.
	
	\begin{lemma}\label{2}
		\cite[Theorem~5.48]{FF}
		Let $f(x)=a_{2}x^{2}+a_{1}x+a_{0}\in \gf_{{p^{n}}}[x]$ with $p$ odd and $a_{2} \neq 0$. Set $\nv{D}:=a_{1}^{2}-4a_{0}a_{2}$ to be the discriminant of $f(x)=0$, and let $\chi$ denote the quadratic character of $\gf_{{p^{n}}}$. Then
		\begin{equation*}
			\sum_{x\in \gf_{{p^{n}}}}\chi(f(x))=\left\{\begin{array}{ll}
				-\chi(a_{2}), & \hbox{if $\nv{D}\neq0$,}\\ 
				(p^{n}-1)\chi(a_{2}),  & \hbox{if $\nv{D}=0$.}
			\end{array}\right.
		\end{equation*}
	\end{lemma}
For $\deg(f(x))\geq 3$, it is challenging to derive an explicit and general formula for the character sum $\sum\limits_{x\in \gf_{p^{n}}}\chi(f(x))$. However, if $f\in\gf_p[x]$ is a squarefree cubic polynomial,
the sum can be computed by considering $\gf_{p^n}$-rational points of an elliptic curve over $\gf_p$.
More specifically, we define $\Gamma_{p,n}$ by
\begin{equation*}
	\label{Gamma}
	\Gamma _{p,n}=\sum_{x\in \gf_{p^{n}}}\chi(f(x)).
\end{equation*}
\nv{(The cubic $f$ being fixed, we do not indicate the dependence of $\Gamma_{p,n}$ on $f$.)}
To evaluate  $\Gamma _{p,n}$, we shall use some elementary concepts from the theory of elliptic curves. Most of the terminology and notation are  borrowed from \cite{SilveEC}. Let $E/\gf_{p}$ be the elliptic curve over $\gf_{p}$:
\begin{equation*}
	E:y^{2}=f(x).
\end{equation*}
Let $N_{p,n}$ denote the number of $\gf_{p^{n}}$-rational points \nv{(including the point at infinity)} on the curve $E/\gf_{p}$. \nv{Since each $x\in\gf_{p^n}$ gives $1+\chi(f(x))$ affine points, we have,} for every $n\geq1$,
\begin{equation*}
	N_{p,n}=p^n+1+\Gamma _{p,n}.
\end{equation*}
Moreover, \nv{by \cite[Theorem~V.2.3.1]{SilveEC},}
\begin{equation}\label{alphabeta}
	\Gamma _{p,n}=-\alpha^{n}-\beta^{n},
\end{equation}
where $\alpha$ and $\beta$ are the complex solutions of the quadratic equation $T^{2}+\Gamma_{p,1}T+p=0$.

We are interested in a specific character sum
	\begin{align*}\label{sum1}
		\Gamma_{3,n}&=\sum_{x\in \gf_{3^{n}}}\chi(x(x^2+x-1)).
	\end{align*}
\nv{This} sum will be helpful in Section \ref{B}  since, as we shall see, the computation of the differential spectrum boils down to evaluating that character sum.  In the following, we give an expression for $\Gamma_{3,n}$ in terms of $n$. One can easily calculate that $\Gamma_{3,1}=2$. The two complex roots of $T^2+2T+3=0$ are
$-1\pm\sqrt{2}i$.
Thus, \eqref{alphabeta} gives the following theorem.
\begin{theorem}\label{gamma3n}With the notation introduced as above, we have
	\[\Gamma_{3,n}=-(-1+ \sqrt{2}i)^n-(-1- \sqrt{2}i)^n.\]
\nv{Equivalently,} 

\[\Gamma_{3,n}=\sum_{k=0}^{\left\lfloor{\frac{n}{2}}\right\rfloor}(-1)^{n+k+1}\binom{n}{2k}2^{k+1}\nv{.}\]
\nv{In particular, $\Gamma_{3,n}$ is an integer.}
\end{theorem}
\nv{The cubic $x(x^2+x-1)$ is squarefree over $\gf_3$, since $x^2+x-1$ has discriminant $5=2\ne0$ in $\gf_3$ and does not vanish at $0$; hence $E:y^2=x(x^2+x-1)$ is indeed an elliptic curve, and $\alpha,\beta=-1\pm\sqrt{-2}$ are the eigenvalues of its Frobenius endomorphism. Since $\alpha$ and $\beta$ are the roots of $T^2+2T+3$, the integers $\Gamma_{3,n}$ satisfy the linear recurrence
\[
\Gamma_{3,n+2}=-2\Gamma_{3,n+1}-3\Gamma_{3,n},\qquad \Gamma_{3,0}=-2,\quad \Gamma_{3,1}=2,
\]
\nv{with the convention $\Gamma_{3,0}:=-\alpha^0-\beta^0=-2$,} which is the most convenient way to compute them. For instance, $\Gamma_{3,3}=-10$, $\Gamma_{3,5}=2$, $\Gamma_{3,7}=86$ and $\Gamma_{3,9}=-190$; these are the values used in the examples of Sections~\ref{D} and~\ref{E}.}

In addition, we have the following bound on $\Gamma_{3,n}$\nv{, which is Hasse's theorem \cite[Theorem~V.1.1]{SilveEC}}.
	\begin{theorem}[\cite{SilveEC}]
		\label{bound}
		Keep the notation as above. Then we have  $|\Gamma_{3,n}|\leq 2\cdot3^{\frac{n}{2}}$.
	\end{theorem}
\nv{It also follows from $|\alpha|=|\beta|=\sqrt3$. It is this bound that will guarantee, for $n\ge5$, that the largest entries of the spectra below actually occur.}

\section{\texorpdfstring{\nv{Character sums over a quartic curve and the associated solution counts}}{Character sums over a quartic curve and the associated solution counts}}\label{B} Let $n$ be a positive odd integer.
In this section, we study the following system of equations 
\begin{equation}\label{abc}
\left\{
\begin{aligned}
	a-b+c&=1,\\
	a^4-b^4-c^4&=1,
\end{aligned}
\right.
\end{equation}
where $(a,b,c)\in(\gf_{3^n})^3$.
\nv{\paragraph{Why this system, and the strategy} By the arithmetic facts recalled in Section~\ref{A}, every $y\in\gf_{3^n}^*$ can be written uniquely as $y=\chi(y)z^4$ with $\chi(z)=1$, and on such elements both exponents $d$ and $e$ studied later act through fourth powers. As a consequence, the systems of equations governing the differential spectra (Theorems~\ref{n_4value} and~\ref{n4new}) reduce to systems of the shape \eqref{abc}, in which the quadratic characters of the unknowns are prescribed. Since the indicator of the condition $\chi(y)=\varepsilon$ on $\gf_{3^n}^*$ is $\frac12\bigl(1+\varepsilon\chi(y)\bigr)$, counting the solutions of \eqref{abc} with prescribed characters amounts to evaluating the eight character sums $\sum\chi(g)$ below. The first ones follow from the PN property of $x^4$ and from two involutions of the solution set (Lemmas~\ref{lem:elementary-base-count}--\ref{lem:elementary-single-sum}). The sum $\sum\chi(abc)$ is the delicate one; it requires a change of variables, a third involution, and a reduction to a linearized equation (Lemmas~\ref{lem:candidate-weight-cancellation}--\ref{lem:elementary-triple-sum}).}

First, we consider the solutions with $abc=0$.
If $a=0$, then $c=b+1$, and the fourth-power equation
reduces to $(b-1)^4=0$, giving $(a,b,c)=(0,1,-1)$.
If $b=0$ or $c=0$, substitution gives $c(c^2+1)=0$
or $b(b^2+1)=0$, respectively.
Since $-1$ is a nonsquare in $\gf_{3^n}$,
both cases give $(a,b,c)=(1,0,0)$.
Thus, there are exactly two solutions with $abc=0$. \nv{These two degenerate solutions are discarded from now on, and we focus on the solutions with nonzero coordinates, for which the quadratic characters are meaningful.}

For $abc\neq 0$, we define 
\begin{equation}\label{eq:quartic-solution-set}
	\mathcal C^*=\left\{(a,b,c)\in(\gf_{3^n}^*)^3:
	a-b+c=1,a^4-b^4-c^4=1
	\right\}.
\end{equation}
Next, we calculate the following character sums
\[
\sum_{(a,b,c)\in\mathcal C^*}\chi(g),
\]
where $g\in\{1,a,b,c,ab,ac,bc,abc\}$.
\begin{lemma}\label{lem:elementary-base-count}
We have
\[
\sum_{(a,b,c)\in\mathcal C^*}\chi(1)=|\mathcal C^*|=3^n-3,
\qquad
\sum_{(a,b,c)\in\mathcal C^*}\chi(c)=0.
\]
\end{lemma}
\begin{proof}
	Substituting $a=b+1-c$ into the second equation of
	\eqref{abc} gives
	\[
	(b+1-c)^4-b^4=c^4+1.
	\]
There is no solution when $c=1$. For $c\ne1$, since $x^4$ over $\gf_{3^n}$ is a PN function, for each $c\in\gf_{3^n}\setminus\{1\}$ there is a unique $b$ satisfying the above equation, and then $a$ follows from $b$ and $c$. The value $c=0$ gives $(a,b,c)=(1,0,0)$, and $c=-1$ gives $(a,b,c)=(0,1,-1)$. Thus, $|\mathcal C^*|=3^n-3$. More precisely, as $(a,b,c)$ ranges over $\mathcal C^*$,
the coordinate $c$ takes each value in
$\gf_{3^n}\setminus\{0,1,-1\}$ exactly once. Hence
\[
\sum_{(a,b,c)\in\mathcal C^*}\chi(c)=0.
\]

\end{proof}

\nv{The solution set $\mathcal C^*$ has a rich group of symmetries, which we now exploit to relate the remaining sums to each other.}

\begin{lemma}\label{lem:elementary-symmetries}
We have
\[
\sum_{(a,b,c)\in\mathcal C^*}\chi(b)
=\sum_{(a,b,c)\in\mathcal C^*}\chi(bc)=0,
\]

\[
\sum_{(a,b,c)\in\mathcal C^*}\chi(ab)
=\sum_{(a,b,c)\in\mathcal C^*}\chi(a),
\]
and
\[
\sum_{(a,b,c)\in\mathcal C^*}\chi(ac)
=-\sum_{(a,b,c)\in\mathcal C^*}\chi(a).
\]
\end{lemma}
\begin{proof}Note that the conditions in the definition of $\mathcal C^*$ can be written as
	\[a-(-c)+(-b)=1, a^4-(-c)^4-(-b)^4=1.\]
The map $(a,b,c)\longmapsto(a,-c,-b)$ is an involution on $\mathcal{C}^*$. By Lemma~\ref{lem:elementary-base-count},
\[\sum_{(a,b,c)\in\mathcal{C}^*}\chi(b)=\sum_{(a,b,c)\in\mathcal{C}^*}\chi(-c)=-\sum_{(a,b,c)\in\mathcal{C}^*}\chi(c)=0\]
Moreover, 
\begin{equation}\label{acab}
\sum_{(a,b,c)\in\mathcal{C}^*}\chi(ac)=\sum_{(a,b,c)\in\mathcal{C}^*}\chi(-ab)=-\sum_{(a,b,c)\in\mathcal{C}^*}\chi(ab).
\end{equation}
Second, the conditions in the definition of $\mathcal C^*$ can be written as
\[\frac{a}{b}-\frac{1}{b}+\frac{c}{b}=1, (\frac{a}{b})^4-(\frac{1}{b})^4-(\frac{c}{b})^4=1.\]
Then we have another involution $(a,b,c)\longmapsto(\frac{a}{b},\frac{1}{b},\frac{c}{b})$ on $\mathcal{C}^*$. By Lemma~\ref{lem:elementary-base-count}, we have
\[\sum_{(a,b,c)\in\mathcal{C}^*}\chi(bc)=\sum_{(a,b,c)\in\mathcal{C}^*}\chi(\frac{1}{b}\cdot\frac{c}{b})=\sum_{(a,b,c)\in\mathcal{C}^*}\chi(c)=0.\]
The second involution also gives
\begin{equation}\label{aba}
\sum_{(a,b,c)\in\mathcal{C}^*}\chi(ab)=\sum_{(a,b,c)\in\mathcal{C}^*}\chi(\frac{a}{b}\cdot\frac{1}{b})=\sum_{(a,b,c)\in\mathcal{C}^*}\chi(a).
\end{equation}
Combining (\ref{acab}) and (\ref{aba}) gives
\[\sum_{(a,b,c)\in\mathcal{C}^*}\chi(ac)=-\sum_{(a,b,c)\in\mathcal{C}^*}\chi(a).\]

\end{proof}

\nv{By Lemma~\ref{lem:elementary-symmetries}, all the sums with an even number of factors among $a,b,c$ are now reduced to $\sum\chi(a)$, which we compute by eliminating $c$ and counting the possible values of $b$.}

\begin{lemma}\label{lem:elementary-single-sum}
We have
\[
\sum_{(a,b,c)\in\mathcal C^*}\chi(a)=\Gamma_{3,n}-2.
\]
\end{lemma}
\begin{proof}
For $(a,b,c)\in\mathcal C^*$, substituting $c=-a+b+1$ into the fourth-power equation gives
\[(a+1)^4-(a-1+b)^4=1.\]
Since $\gcd(4,3^n-1)=2$, for a given $a$, the number of $b$ satisfying the above equation is $1+\chi((a+1)^4-1)$. Noting that $a\neq 0$ and that $a=1$ gives $b=0$, we have 
\begin{align*}
\sum_{(a,b,c)\in\mathcal{C}^*}\chi(a)
&=\sum_{a\neq 0,1}\chi(a)(1+\chi((a+1)^4-1))\\
&=\sum_{a\neq 0,1}\chi(a)+\sum_{a\neq 0,1}\chi(a((a+1)^4-1))\\
&=-\chi(1)+\sum_{a\in\gf_{3^n}}\chi(a^2(a^2-a-1)(a-1))\\
&=-\chi(1)-\chi(1)+\sum_{a\in\gf_{3^n}}\chi((a^2-a-1)(a-1))\\
&=-2+\sum_{a\in\gf_{3^n}}\chi(a(a^2+a-1))\\
&=\Gamma_{3,n}-2.
\end{align*}
In the fourth equality, removing the square factor $a^2$ changes the term at $a=0$ from $0$ to $\chi((-1)(-1))=\chi(1)$, so a correction of $-\chi(1)$ is needed. In the fifth equality, we use $\chi(1)=1$ and replace the summation variable $a$ by $a+1$. \nv{Note also that, for $a\ne0,1$, we have $(a+1)^4\ne1$, so that the count $1+\chi\bigl((a+1)^4-1\bigr)$ of the values of $b$ is indeed the number of solutions of $u^4=(a+1)^4-1$ with $u=a-1+b$, by the second arithmetic fact of Section~\ref{A}.}

\end{proof}

\begin{subequations}
Finally, we calculate $\sum_{(a,b,c)\in\mathcal C^*}\chi(abc)$. \nv{This last sum is of a different nature: the product $abc$ is not reduced to the previous sums by the involutions used above, and a direct elimination of one variable does not lead to a sum that Lemma~\ref{2} or the curve $E$ can evaluate. The key idea is to parametrize $\mathcal C^*$ by $a$ and an auxiliary quantity $k$ in which the product $abc$ becomes, up to a fourth power, a quadratic polynomial in $k$.} For $(a,b,c)\in\mathcal C^*$, we have $a\ne0,1$, as observed in the proof of Lemma~\ref{lem:elementary-single-sum}. Put
\[
k=\frac{b-c-bc}{a^2}.
\]
Using $b-c=a-1$ and $bc=a-1-a^2k$, the equation
$b^4+c^4=a^4-1$ simplifies to \nv{the following equation. Indeed, for $s=b-c$ and $p=bc$ we have, in characteristic~$3$, $b^4+c^4=(s^2+2p)^2-2p^2=s^4+s^2p-p^2$, and substituting $s=a-1$, $p=a-1-a^2k$ gives the identity
\[
b^4+c^4-(a^4-1)=-a\bigl(a^3k^2+(a^3-a^2)k+a-1\bigr).
\]
Since $a\ne0$, the equation $b^4+c^4=a^4-1$ is equivalent to}
\begin{equation}\label{eq:direct-candidates}
a^3k^2+(a^3-a^2)k+a-1=0.
\end{equation}
It follows that $bc=a-1-a^2k=-a^3k(k+1)$ and $abc=-a^4k(k+1)$. In particular, $k\ne0,-1$, since $abc\ne0$.

Define 
\[
\mathcal R=\left\{(a,k)\in\gf_{3^n}^2:
a\ne0,1,\ k\ne0,-1,\
a^3k^2+(a^3-a^2)k+a-1=0\right\}.
\]
Every triple $(a,b,c)\in\mathcal C^*$ determines a pair
$(a,k)\in\mathcal R$. After the following lemma, we determine
which pairs in $\mathcal R$ correspond to triples
in $\mathcal C^*$.

\begin{lemma}\label{lem:candidate-weight-cancellation}
We have
\begin{equation}\label{eq:candidate-weight-cancellation}
\sum_{(a,k)\in\mathcal R}\chi\bigl(k(k+1)\bigr)=0.
\end{equation}
\end{lemma}
\begin{proof}
For $(a,k)\in\mathcal R$, the defining equation can be written as
\[
a^2k(1-a-ak)=a-1.
\]
Hence
\[
1-a-ak=-\frac{1-a}{a^2k}.
\]
Since $a\ne1$ and $k\ne0$ for every $(a,k)\in\mathcal R$,
we define
\[
\mu:(a,k)\longmapsto(a',k')
=\left(\frac{ak}{1-a},\frac{1-a-ak}{k}\right).
\]
	It follows from the above identity that
\[
a'-1=\frac1{a^2k},\qquad
k'=-\frac{1-a}{a^2k^2},\qquad
k'+1=\frac{(1-a)(k+1)}k.
\]
Thus $a'\ne0,1$ and $k'\ne0,-1$. \nv{Moreover, $a'k'=-\frac{1}{ak}$, hence
\[
a'^2k'=a'\cdot a'k'=-\frac{1}{1-a}
\quad\text{and}\quad
1-a'-a'k'=-\frac1{a^2k}+\frac1{ak}=-\frac{1-a}{a^2k}.
\]
Therefore $a'^2k'(1-a'-a'k')=\frac{1}{a^2k}=a'-1$, which is the defining equation of $\mathcal R$ written in the form $a'^2k'(1-a'-a'k')=a'-1$. Hence $(a',k')\in\mathcal R$. Furthermore,
\[
\frac{a'k'}{1-a'}=\Bigl(-\frac{1}{ak}\Bigr)\bigl(-a^2k\bigr)=a,
\qquad
\frac{1-a'-a'k'}{k'}=\frac{-(1-a)/(a^2k)}{-(1-a)/(a^2k^2)}=k,
\]
so that $\mu(\mu(a,k))=(a,k)$.} Thus $\mu$ is a permutation of $\mathcal R$ with
$\mu^{-1}=\mu$. Finally,
\begin{align*}
k(k+1)k'(k'+1)
&=\frac{(k+1)^2(1-a)(1-a-ak)}k\\
&=-\left(\frac{(k+1)(1-a)}{ak}\right)^2.
\end{align*}
Since $\chi(-1)=-1$, we obtain
\[
\chi\bigl(k(k+1)\bigr)=-\chi\bigl(k'(k'+1)\bigr).
\]
Summing over all the pairs in $\mathcal R$ and using the fact that
$\mu$ is a permutation of $\mathcal R$, we obtain
\[
\sum_{(a,k)\in\mathcal R}\chi\bigl(k(k+1)\bigr)
=-\sum_{(a',k')\in\mathcal R}\chi\bigl(k'(k'+1)\bigr)=-\sum_{(a,k)\in\mathcal R}\chi\bigl(k(k+1)\bigr).
\]
\end{proof}
\nv{In other words, the involution $\mu$ exchanges the pairs of $\mathcal R$ on which $\chi\bigl(k(k+1)\bigr)=1$ with those on which it equals $-1$. This cancellation is what allows us, in the next lemma, to replace a sum over the pairs that lift to $\mathcal C^*$ by a sum over the pairs that do \emph{not} lift, which turn out to be much easier to count.}

\begin{lemma}\label{lem:direct-triple-reduction}
We have
\[
\sum_{(a,b,c)\in\mathcal C^*}\chi(abc)
=2\sum_{\substack{k\in\mathbb F_{3^n}\setminus\{0,-1\}\\
		\chi(-k(k^2+1))=-1}}
\chi\bigl(k(k+1)\bigr).
\]
\end{lemma}
\begin{proof}
We first determine which pairs in $\mathcal{R}$ give rise to triples in $\mathcal C^*$. For $(a,k)\in\mathcal R$, the required $b,c$ must satisfy $b-c=a-1$ and $ bc=a-1-a^2k$. Equivalently, $b$ and $-c$ are the roots in $\mathbb F_{3^n}$ of
\[
X^2-(a-1)X-(a-1-a^2k)=0.
\]
The discriminant of this quadratic is
\[
\Delta_{b,c}=(a-1)^2+4(a-1-a^2k)=a^2-a-a^2k.
\]
Put $\delta_k=-k(k^2+1)$. Since $k\ne0$ and $-1$ is a nonsquare
in $\mathbb F_{3^n}$, we have $\delta_k\ne0$.
The defining equation of $\mathcal R$ gives\nv{, since one checks that in characteristic~$3$
\[
(ak+1)^2(a^2-a-a^2k)-a^4\delta_k=a\bigl(a^3k^2+(a^3-a^2)k+a-1\bigr),
\]}
\begin{equation}\label{eq:direct-discriminant}
(ak+1)^2\Delta_{b,c}=a^4\delta_k.
\end{equation}
Since $a^4\delta_k\ne0$, both $ak+1$ and $\Delta_{b,c}$ are nonzero. Hence $\chi(\Delta_{b,c})=\chi(\delta_k)$. Let
\[
\begin{aligned}
\mathcal R_+&=\{(a,k)\in\mathcal R:\chi(\delta_k)=1\},\\
\mathcal R_-&=\{(a,k)\in\mathcal R:\chi(\delta_k)=-1\}.
\end{aligned}
\]
These two sets form a disjoint partition of $\mathcal R$. For a pair in $\mathcal R_-$, the quadratic has no root in
$\mathbb F_{3^n}$. For a pair in $\mathcal R_+$, the quadratic has two distinct roots.
Either root can be chosen as $b$, and the other must be $-c$.
Thus, if one choice gives $(a,b,c)$, the other gives $(a,-c,-b)$.
These two triples are distinct since $b\ne -c$.
\nv{Both triples belong to $\mathcal C^*$. Indeed, $b-c=a-1$ gives $a-b+c=1$; next, $bc=a-1-a^2k=-a^3k(k+1)\ne0$ by the defining equation of $\mathcal R$, so $b,c\ne0$; finally, the identity $b^4+c^4-(a^4-1)=-a\bigl(a^3k^2+(a^3-a^2)k+a-1\bigr)$ established before \eqref{eq:direct-candidates} only uses $b-c=a-1$ and $bc=a-1-a^2k$, hence $a^4-b^4-c^4=1$. The same holds for $(a,-c,-b)$.}

Conversely, every triple $(a,b,c)\in\mathcal C^*$ determines a pair
$(a,k)\in\mathcal R$. Substituting $a-1=b-c$ and $a-1-a^2k=bc$
into the discriminant gives
\[
\Delta_{b,c}
=(a-1)^2+4(a-1-a^2k)
=(b-c)^2+4bc
=(b+c)^2.
\]
The identity $(ak+1)^2\Delta_{b,c}=a^4\delta_k$ has a nonzero
right-hand side, so $\Delta_{b,c}\ne0$ and $ak+1\ne0$. Thus $\chi(\Delta_{b,c})=1$. Since $a^4$ and $(ak+1)^2$ are
nonzero squares, the same identity gives
$\chi(\delta_k)=\chi(\Delta_{b,c})=1$. Hence $(a,k)\in\mathcal R_+$. Together with the two choices of $(b,c)$ for each pair in
$\mathcal R_+$, this shows that the map $(a,b,c)\mapsto(a,k)$
from $\mathcal C^*$ onto $\mathcal R_+$ is two-to-one.

Recall that $abc=-a^4k(k+1)$. Thus, for each of the two triples
associated with $(a,k)\in\mathcal R_+$, we have
\[
\chi(abc)=\chi\bigl(-a^4k(k+1)\bigr)
=-\chi\bigl(k(k+1)\bigr).
\]
It follows that
\[
\sum_{(a,b,c)\in\mathcal C^*}\chi(abc)
=-2\sum_{(a,k)\in\mathcal R_+}\chi\bigl(k(k+1)\bigr).
\]
By Lemma~\ref{lem:candidate-weight-cancellation},
\[
\sum_{(a,k)\in\mathcal R_+}\chi\bigl(k(k+1)\bigr)
+\sum_{(a,k)\in\mathcal R_-}\chi\bigl(k(k+1)\bigr)=0.
\]
Consequently,
\[
\sum_{(a,b,c)\in\mathcal C^*}\chi(abc)
=2\sum_{(a,k)\in\mathcal R_-}\chi\bigl(k(k+1)\bigr).
\]

It remains to count the pairs in $\mathcal R_-$ for a fixed $k$. Fix $k\in\gf_{3^n}\setminus\{0,-1\}$ with $\chi(\delta_k)=-1$. For $(a,k)\in\mathcal R_-$, we have $ak+1\ne0$ by \nv{\eqref{eq:direct-discriminant}}.
Put
\[
z=\frac{a}{ak+1}.
\]
Then
\[
1-kz=\frac{1}{ak+1}\ne0,\qquad a=\frac{z}{1-kz}.
\]
Since $\Delta_{b,c}=a(a-1-ak)$, equation~\eqref{eq:direct-discriminant} gives
\[
a-1-ak=a\delta_kz^2.
\]
Substituting $a=z/(1-kz)$ into this equation yields
\begin{equation}\label{eq:direct-linearized}
\delta_kz^3-z=-1.
\end{equation}
The map $L_k:z\mapsto\delta_kz^3-z$ is $\gf_3$-linear on $\gf_{3^n}$. If a nonzero $z$ belonged to its kernel, then $z^2=1/\delta_k$, contradicting $\chi(\delta_k)=-1$. Thus its kernel is $\{0\}$. Since $\gf_{3^n}$ is finite, $L_k$ is bijective, and~\eqref{eq:direct-linearized} has exactly one solution $z$.

 Conversely, this solution satisfies $z\ne0$. It also satisfies $1-kz\ne0$: otherwise $z=1/k$, and~\eqref{eq:direct-linearized} would give $\delta_k-k^2+k^3=-k(k+1)=0$, contrary to $k\ne0,-1$. Set
\[
a=\frac{z}{1-kz}.
\]
Substitution gives
\[
a^3k^2+(a^3-a^2)k+a-1
=-\frac{\delta_kz^3-z+1}{(1-kz)^3}=0.
\]
Moreover, $a\ne0$ because $z\ne0$, and $a=1$ would give $k^2=0$ in the above equation, contrary to $k\ne0$. Hence $(a,k)\in\mathcal R_-$. The transformations between $a$ and $z$ are inverse to each other, so for each such $k$ there is exactly one pair $(a,k)\in\mathcal R_-$. Therefore,
\[
\sum_{(a,k)\in\mathcal R_-}\chi\bigl(k(k+1)\bigr)
=\sum_{\substack{k\in\gf_{3^n}\setminus\{0,-1\}\\\chi(\delta_k)=-1}}
\chi\bigl(k(k+1)\bigr),
\]
which proves the lemma.
\end{proof}
\nv{The lemma thus reduces a sum over a curve to a sum over a single variable $k$, weighted by a quadratic and a cubic condition. Combining it with Lemma~\ref{2} and with the elliptic curve of Section~\ref{A} yields the remaining sum.}

\end{subequations}

\begin{lemma}\label{lem:elementary-triple-sum}
We have
\[
\sum_{(a,b,c)\in\mathcal C^*}\chi(abc)=\Gamma_{3,n}-2.
\]
\end{lemma}
\begin{proof}
By Lemma~\ref{lem:direct-triple-reduction},
\begin{align*}
\sum_{(a,b,c)\in\mathcal C^*}\chi(abc)
&=2\sum_{\substack{k\in\gf_{3^n}\setminus\{0,-1\}\\\chi(\delta_k)=-1}}
\chi\bigl(k(k+1)\bigr)\\
&=\sum_{k\in\gf_{3^n}}\chi\bigl(k(k+1)\bigr)
\bigl(1-\chi(\delta_k)\bigr).
\end{align*}
For the second equality, note that for $k\ne0,-1$ we have
\[
1-\chi(\delta_k)=
\begin{cases}
2,&\chi(\delta_k)=-1,\\
0,&\chi(\delta_k)=1.
\end{cases}
\]
The added terms $k=0$ and $k=-1$ vanish because $\chi(k(k+1))=0$.
By Lemma~\ref{2},
\[
\sum_{k\in\gf_{3^n}}\chi\bigl(k(k+1)\bigr)=-1.
\]
Moreover,
\begin{align*}
\sum_{k\in\gf_{3^n}}\chi\bigl(k(k+1)\delta_k\bigr)
&=\sum_{k\in\gf_{3^n}}\chi\bigl(-k^2(k+1)(k^2+1)\bigr)\\
&=-\sum_{k\in\gf_{3^n}\setminus\{0\}}\chi\bigl((k+1)(k^2+1)\bigr)\\
&=1-\sum_{k\in\gf_{3^n}}\chi\bigl((k+1)(k^2+1)\bigr)\\
&=1-\Gamma_{3,n}.
\end{align*}
Here the second equality uses $\chi(-1)=-1$ and $\chi(k^2)=1$ for $k\ne0$. In the third equality, the omitted $k=0$ term is $\chi(1)=1$. The last equality follows by putting $x=k+1$, since $(k+1)(k^2+1)=x(x^2+x-1)$.
Therefore,
\[
\sum_{(a,b,c)\in\mathcal C^*}\chi(abc)
=-1-(1-\Gamma_{3,n})=\Gamma_{3,n}-2.
\]
\end{proof}

We now use the preceding character sums to obtain the following theorem.

\begin{theorem}\label{N1}
	For $\varepsilon_1,\varepsilon_2,\varepsilon_3\in\{1,-1\}$, let
	$\mathcal N_{(\varepsilon_1,\varepsilon_2,\varepsilon_3)}$ be the number
	of solutions $\nv{(a,b,c)}\in(\mathbb F_{3^n}^*)^3$ of \nv{the system \eqref{abc}, that is, the number of elements $(a,b,c)\in\mathcal C^*$,}
	with $\nv{(\chi(a),\chi(b),\chi(c))}
	=(\varepsilon_1,\varepsilon_2,\varepsilon_3)$. Then
	\[
	\mathcal N_{(\varepsilon_1,\varepsilon_2,\varepsilon_3)}
	=\frac18\Bigl(3^n-3+
	\varepsilon_1(1+\varepsilon_2-\varepsilon_3+
	\varepsilon_2\varepsilon_3)(\Gamma_{3,n}-2)\Bigr).
	\]
\end{theorem}

\begin{proof}
	Expanding the product and applying
	Lemmas~\ref{lem:elementary-base-count},
	\ref{lem:elementary-symmetries},
	\ref{lem:elementary-single-sum}, and~\ref{lem:elementary-triple-sum}
	gives
	\begin{align*}
		\mathcal N_{(\varepsilon_1,\varepsilon_2,\varepsilon_3)}
		&=\frac18\sum_{(a,b,c)\in\mathcal C^*}
		(1+\varepsilon_1\chi(a))(1+\varepsilon_2\chi(b))
		(1+\varepsilon_3\chi(c))\\
		&=\frac18\Bigl(3^n-3+
		(\varepsilon_1+\varepsilon_1\varepsilon_2
		-\varepsilon_1\varepsilon_3+\varepsilon_1\varepsilon_2\varepsilon_3)
		(\Gamma_{3,n}-2)\Bigr).
	\end{align*}
\end{proof}
\nv{It is worth noting that the coefficient $\varepsilon_1(1+\varepsilon_2-\varepsilon_3+\varepsilon_2\varepsilon_3)$ only takes the values $\pm2$: it equals $2\varepsilon_1$ if $\varepsilon_2=1$ and $-2\varepsilon_1\varepsilon_3$ if $\varepsilon_2=-1$. Hence each of the eight sign classes contains exactly $\frac18\bigl(3^n-3\pm2(\Gamma_{3,n}-2)\bigr)$ solutions; the eight classes split into two groups of four classes of equal size, and the deviation from the uniform value $\frac18(3^n-3)$ is governed entirely by the elliptic curve $E$.}

\nv{The following symmetries hold for an arbitrary exponent; they were used in \cite[Proposition~5]{YMT} for another exponent, and we include the short proof for completeness.

\begin{lemma}\label{lem:sym}
Let $t$ be a positive integer and, for $i,j,k\in\{\pm1\}$, let $m_{(i,j,k)}$ be the number of solutions $(y_1,y_2,y_3)\in(\gf_{3^n}^*)^3$ of the system $y_1-y_2+y_3=1$, $y_1^t-y_2^t+y_3^t=1$ with $(\chi(y_1),\chi(y_2),\chi(y_3))=(i,j,k)$. Then
\[
m_{(1,1,-1)}=m_{(1,-1,1)}=m_{(-1,1,1)}=m_{(-1,-1,-1)}
\quad\text{and}\quad
m_{(1,-1,-1)}=m_{(-1,-1,1)}.
\]
\end{lemma}
\begin{proof}
The maps $\sigma:(y_1,y_2,y_3)\mapsto(y_3,y_2,y_1)$ and $\tau:(y_1,y_2,y_3)\mapsto(y_2/y_1,\,y_3/y_1,\,1/y_1)$ preserve the solution set: this is clear for $\sigma$, and for $\tau$ it follows by dividing both equations by $y_1$ and $y_1^t$, respectively. They act on the characters by $(i,j,k)\mapsto(k,j,i)$ and $(i,j,k)\mapsto(ij,ik,i)$. Hence $\tau$ maps the class $(1,1,-1)$ onto $(1,-1,1)$, $\sigma$ maps $(1,1,-1)$ onto $(-1,1,1)$, $\tau$ maps $(-1,1,1)$ onto $(-1,-1,-1)$, and $\sigma$ maps $(1,-1,-1)$ onto $(-1,-1,1)$. Since $\sigma$ and $\tau$ are injective maps of the finite solution set into itself, they are bijections, and the result follows.
\end{proof}}

Now we can determine the number of solutions in $(\gf_{3^n}^*)^3$ of the following equation system (\ref{n_4equationsystem}), which plays a crucial role in determining the differential spectrum. \nv{The proof follows the strategy announced at the beginning of this section: we split the solutions according to the quadratic characters of $y_1,y_2,y_3$, use the \nv{elementary} symmetries \nv{of Lemma~\ref{lem:sym}} to reduce to four sign patterns, and treat each pattern by writing $y_i=\chi(y_i)z_i^4$.}

\begin{theorem}\label{n_4value}
		Let $n_4$ denote the number of solutions $(y_1,y_2,y_3)\in(\gf_{3^n}^*)^3$ of the system of equations 
		\begin{equation}\label{n_4equationsystem}
			\left\{ \begin{array}{ll}
				{y_1} - {y_2} + {y_3} - 1 &= 0\\
				{y^d_1} - {y^d_2} + {y^d_3} - 1 &= 0,
			\end{array} \right.
		\end{equation}
		where $n$ is a \nv{positive} odd integer, $d=\frac{3^{n+1}-1}{8}$ when $n\equiv 3 \pmod 4$ and $d=\frac{3^{n+1}-1}{8}+\frac{3^n-1}{2}$ when $n\equiv 1 \pmod 4$. Then we have
		\[n_4=\frac{1}{2}(5\cdot3^{n}+2\Gamma_{3,n}-13),\]
		where $\Gamma_{3,n}$ is determined in Theorem \ref{gamma3n}.
	\end{theorem}
	\begin{proof}
		Denote by $n_{(i,j,k)}$ the number of solutions $(y_1,y_2,y_3)$ of \eqref{n_4equationsystem} with $(\chi(y_1), \chi(y_2), \chi(y_3))=(i,j,k)$, where $i,j,k\in\{\pm 1\}$. By \nv{Lemma~\ref{lem:sym}}, we have $n_{(1,1,-1)}=n_{(1,-1,1)}=n_{(-1,1,1)}=n_{(-1,-1,-1)}$ and $n_{(1,-1,-1)}=n_{(-1,-1,1)}$. Then 
	\begin{equation}\label{relationn4}
		n_{4}=n_{(1,1,1)}+4n_{(1,1,-1)}+2n_{(1,-1,-1)}+n_{(-1,1,-1)}.
	\end{equation}	
		For each $y_i\in\gf_{3^n}^*$, $y_i/\chi(y_i)$ is a square since $\chi(-1)=-1$. Moreover, since $\gcd(4,3^n-1)=2$, there exists a unique element, namely $z_i$, such that $y_i=\chi(y_i)z^4_i$ and $\chi(z_i)=1$. Consequently, 
		\[y^d_i=z^{4d}_i=z^{\frac{3^n+1}{2}}_i=\chi(z_i)z_i=z_i\]
		since $d$ is even and $4d\equiv \frac{3^n+1}{2} (\mathrm{mod}~(3^n-1))$ \nv{(see Remark~\ref{rem:d-dprime})}. To determine $n_{(1,1,1)}$, $n_{(1,1,-1)}$, $n_{(1,-1,-1)}$ and $n_{(-1,1,-1)}$, we shall distinguish four cases and  discuss \eqref{n_4equationsystem} in each case.
		\begin{enumerate}
		\item Case \rm\uppercase\expandafter{\romannumeral1}. ($\chi(y_{1}), \chi(y_2), \chi(y_3))=(1,1,1)$. Let $y_i=z_i^4$ with $\chi(z_i)=1$ for $i=1,2,3$.
		Then (\ref{n_4equationsystem}) becomes
		\begin{equation}\label{111}
			\left\{ \begin{aligned}{}
				{z^4_1} - {z^4_2} + {z^4_3} - 1 &= 0\\
				{z_1}- {z_2} + {z_3} - 1 &= 0.
			\end{aligned} \right.
		\end{equation}
	From (\ref{111}), we obtain $z_1=z_2+1-z_3$ and then
	\begin{equation}\label{111z23}
		(z_2+1-z_3)^4-z^4_2=1-z^4_3.
	\end{equation}
	If $z_3=1$, then (\ref{111z23}) holds for all $z_2\in\gf_{{3^n}}$ with $\chi(z_2)=1$. Consequently, $z_1=z_2+1-z_3=z_2$ is a square element. \nv{Hence the triples $(z_2,z_2,1)$ with $\chi(z_2)=1$ are solutions of \eqref{111}.} If $z_3\neq 1$, then (\ref{111z23}) can be rewritten as
\begin{equation}\label{111z23'}
	(z_2+1-z_3)^4-z^4_2=(z_3+1-z_3)^4-z^4_3.
\end{equation}
For each given $z_3$, since $x^4$ is a PN function, $(x+a)^4-x^4=b$ has only one solution in $\gf_{{3^n}}$ when $a\in\gf_{{3^n}}^*$ and $b\in\gf_{{3^n}}$. Then we obtain $z_2=z_3$ from (\ref{111z23'})\nv{; consequently,} $z_1=z_2+1-z_3=1$. \nv{Hence the solutions of \eqref{111} with $z_3\ne1$ are the triples $(1,z_3,z_3)$ with $\chi(z_3)=1$ and $z_3\neq 1$.} We conclude that $n_{(1,1,1)}=2\cdot\frac{3^n-1}{2}-1=3^n-2$. 
		\item Case \rm\uppercase\expandafter{\romannumeral2}. $(\chi(y_{1}), \chi(y_2), \chi(y_3))=(1,1,-1)$. Let $y_1=z_1^4$, $y_2=z^4_2$ and $y_3=-z^4_3$ with $\chi(z_i)=1$ for $i=1,2,3$. Then (\ref{n_4equationsystem}) becomes
		\begin{equation*}\label{n(1,1,-1)}
			\left\{ \begin{aligned}{}
				{z^4_1} - {z^4_2} - {z^4_3} - 1 &= 0\\
				{z_1}- {z_2} + {z_3} - 1 &= 0.
			\end{aligned} \right.
		\end{equation*}
	
	By Theorem \ref{N1} \nv{with $(\varepsilon_1,\varepsilon_2,\varepsilon_3)=(1,1,1)$ and $(a,b,c)=(z_1,z_2,z_3)$}, we have $n_{(1,1,-1)}=\frac{1}{8}(3^n+2\Gamma_{3,n}-7)$, where $\Gamma_{3,n}$ is determined in Theorem \ref{gamma3n}.	
		
		\item Case \rm\uppercase\expandafter{\romannumeral3}. ($\chi(y_{1}), \chi(y_2), \chi(y_3))=(1,-1,-1)$. Let $y_1=z_1^4$, $y_2=-z^4_2$ and $y_3=-z^4_3$ with $\chi(z_i)=1$ for $i=1,2,3$. Then (\ref{n_4equationsystem}) becomes
		\begin{equation}\label{1-1-1}
			\left\{ \begin{aligned}{}
				{z^4_1} + {z^4_2} - {z^4_3} - 1 &= 0\\
				{z_1}- {z_2} + {z_3} - 1 &= 0.
			\end{aligned} \right.
		\end{equation}

	From (\ref{1-1-1}), we obtain $z_3=z_2+1-z_1$ and then
\begin{equation}\label{1-1-1z12}
	z^4_2-(z_2+1-z_1)^4=1-z^4_1.
\end{equation}
If $z_1=1$, then (\ref{1-1-1z12}) holds for all $z_2\in\gf_{{3^n}}$ with $\chi(z_2)=1$. Consequently, $z_3=z_2+1-z_1=z_2$ is a square element. \nv{Hence the triples $(1,z_2,z_2)$ with $\chi(z_2)=1$ are solutions of \eqref{1-1-1}.} If $z_1\neq 1$, then (\ref{1-1-1z12}) can be rewritten as
\begin{equation}\label{1-1-1z12'}
	z^4_2-(z_2+1-z_1)^4=(-1)^4-(-1+1-z_1)^4.
\end{equation}
Since $x^4$ is a PN function, we obtain $z_2=-1$ from (\ref{1-1-1z12'}), which contradicts $\chi(z_2)=1$. We conclude that $n_{(1,-1,-1)}=\frac{3^n-1}{2}$. 

			\item Case \rm\uppercase\expandafter{\romannumeral4}. ($\chi(y_{1}), \chi(y_2), \chi(y_3))=(-1,1,-1)$. Let $y_1=-z_1^4$, $y_2=z^4_2$ and $y_3=-z^4_3$ with $\chi(z_i)=1$ for $i=1,2,3$. Then (\ref{n_4equationsystem}) becomes
		\begin{equation}\label{-11-1}
			\left\{ \begin{aligned}{}
				-{z^4_1} - {z^4_2} - {z^4_3} - 1 &= 0\\
				{z_1}- {z_2} + {z_3} - 1 &= 0.
			\end{aligned} \right.
		\end{equation}
	
		From (\ref{-11-1}), we obtain $z_1=z_2+1-z_3$ and then
	\begin{equation}\label{-11-1z23}
		(z_2+1-z_3)^4+z_2^4+z^4_3+1=0.
	\end{equation}
\nv{Since $z_1=z_2+1-z_3$, one checks that, in characteristic~$3$,
\[
(z_2+1-z_3)^4+z_2^4+z_3^4+1=-\Bigl[(z^2_2+z^2_3-z_2z_3+z_2-z_3+1)^2+z_1z_2z_3\Bigr].
\]
Hence} (\ref{-11-1z23}) can be rewritten as
\[(z^2_2+z^2_3-z_2z_3+z_2-z_3+1)^2=-z_2z_3(z_2+1-z_3)=-z_1z_2z_3,\]
which has no solution since $\chi(z_1z_2z_3)=1$. Then $n_{(-1,1,-1)}=0$.

		\end{enumerate}	
		\nv{Using} the values of $n_{(1,1,1)}$, $n_{(1,1,-1)}$, $n_{(1,-1,-1)}$ and $n_{(-1,1,-1)}$, we have
	\begin{align*}
		n_{4}=n_{(1,1,1)}+4n_{(1,1,-1)}+2n_{(1,-1,-1)}+n_{(-1,1,-1)}=\frac{1}{2}(5\cdot3^{n}+2\Gamma_{3,n}-13)
	\end{align*}  
	by (\ref{relationn4}), which completes the proof.
	\end{proof}
	
\begin{theorem}\label{n4new}
	Let $n$ be a \nv{positive} odd integer. Denote by $\tilde{n}_4$ the number of solutions $(y_1,y_2,y_3)\in(\gf_{3^n}^*)^3$ of the equation system
	\begin{equation}\label{tilden4}
		\left\{ \begin{array}{ll}
			{y_1} - {y_2} + {y_3} - 1 &= 0\\
			{y^e_1} - {y^e_2} + {y^e_3} - 1 &= 0,
		\end{array} \right.
	\end{equation}
	where $e=\frac{3^n+7}{2}$ is an odd integer. Then we have
	\[\tilde{n}_4=\frac{1}{2}(7\cdot3^{n}+2\Gamma_{3,n}-19),\]
	where $\Gamma_{3,n}$ is determined in Theorem \ref{gamma3n}.
\end{theorem}
\begin{proof}
	Denote by $\tilde{n}_{(i,j,k)}$ the number of solutions $(y_1,y_2,y_3)$ of \eqref{tilden4} with $(\chi(y_1), \chi(y_2), \chi(y_3))=(i,j,k)$, where $i,j,k\in\{\pm 1\}$. By \nv{Lemma~\ref{lem:sym}}, we obtain $\tilde{n}_{(1,1,-1)}=\tilde{n}_{(1,-1,1)}=\tilde{n}_{(-1,1,1)}=\tilde{n}_{(-1,-1,-1)}$ and $\tilde{n}_{(1,-1,-1)}=\tilde{n}_{(-1,-1,1)}$. Moreover, (\ref{tilden4}) can be rewritten as
	\begin{equation*}\label{tilden4'}
		\left\{ \begin{array}{ll}
			{(-y_2)} - (-y_1) + {y_3} - 1 &= 0\\
			 {(-y_2)^e}-(-y_1)^e + {y^e_3} - 1 &= 0
		\end{array} \right. 
	\end{equation*}
	since $e$ is odd. Then $(y_1,y_2,y_3)$ is a solution of (\ref{tilden4}) if and only if $(-y_2,-y_1,y_3)$ is a solution of (\ref{tilden4}), i.e., $\tilde{n}_{(1,1,1)}=\tilde{n}_{(-1,-1,1)}$. We have 
	\[\tilde{n}_{4}=3\tilde{n}_{(1,1,1)}+4\tilde{n}_{(1,1,-1)}+\tilde{n}_{(-1,1,-1)}.\]
	Since $e=4+(3^n-1)/2$, for each $i=1,2,3$ we have
	\[
	y_i^e=y_i^{(3^n-1)/2}y_i^4=\chi(y_i)y_i^4.
	\]
	Thus \eqref{tilden4} is equivalent to
\begin{equation}\label{eq:tilden4-quartic}
	\begin{cases}
		y_1-y_2+y_3=1,\\
		\chi(y_1)y_1^4-\chi(y_2)y_2^4+\chi(y_3)y_3^4=1.
	\end{cases}
\end{equation}
	We now consider the \nv{following three cases}.

\begin{enumerate}
\item Case \rm\uppercase\expandafter{i}. ($\chi(y_{1}), \chi(y_2), \chi(y_3))=(1,1,1)$. Then (\ref{eq:tilden4-quartic}) becomes
\begin{equation*}
	\left\{ \begin{aligned}{}
		{y_1}- {y_2} + {y_3} - 1 &= 0\\
		{y^4_1} - {y^4_2} + {y^4_3} - 1 &= 0.
	\end{aligned} \right.
\end{equation*}

Similar to the proof of Case I in Theorem \ref{n_4value}, we obtain $\tilde{n}_{(1,1,1)}=3^n-2$.

\item Case \rm\uppercase\expandafter{ii}. ($\chi(y_{1}), \chi(y_2), \chi(y_3))=(1,1,-1)$.
Then (\ref{eq:tilden4-quartic}) becomes
\begin{equation*}
	\left\{ \begin{aligned}{}
		{y_1}- {y_2} + {y_3} - 1 &= 0\\
		{y^4_1} - {y^4_2} - {y^4_3} - 1 &= 0.
	\end{aligned} \right.
\end{equation*}

By Theorem \ref{N1} \nv{with $(\varepsilon_1,\varepsilon_2,\varepsilon_3)=(1,1,-1)$ and $(a,b,c)=(y_1,y_2,y_3)$}, we have $\tilde{n}_{(1,1,-1)}=\frac{1}{8}(3^n+2\Gamma_{3,n}-7)$, where $\Gamma_{3,n}$ is determined in Theorem \ref{gamma3n}.

\item Case \rm\uppercase\expandafter{iii}. ($\chi(y_{1}), \chi(y_2), \chi(y_3))=(-1,1,-1)$. Then (\ref{eq:tilden4-quartic}) becomes
\begin{equation*}
	\left\{ \begin{aligned}{}
		{y_1}- {y_2} + {y_3} - 1 &= 0\\
		-{y^4_1} - {y^4_2} - {y^4_3} - 1 &= 0.
	\end{aligned} \right.
\end{equation*}

Similar to the proof of Case IV in Theorem \ref{n_4value}, we obtain 
\[(y^2_2+y^2_3-y_2y_3+y_2-y_3+1)^2=-y_1y_2y_3,\]
which has no solution since $\chi(y_1y_2y_3)=1$. Then $\tilde{n}_{(-1,1,-1)}=0$.

\end{enumerate}
	By the values of $\tilde{n}_{(1,1,1)}$, $\tilde{n}_{(1,1,-1)}$ and $\tilde{n}_{(-1,1,-1)}$, we have
\begin{align*}
	\tilde{n}_{4}=3\tilde{n}_{(1,1,1)}+4\tilde{n}_{(1,1,-1)}+\tilde{n}_{(-1,1,-1)}=\frac{1}{2}(7\cdot3^{n}+2\Gamma_{3,n}-19),
\end{align*}  
which completes the proof.
\end{proof}
\nv{Comparing Theorems~\ref{n_4value} and~\ref{n4new}, the two exponents $d$ and $e$ lead to counts that differ in their main terms, $\frac52\,3^n$ versus $\frac72\,3^n$, while the fluctuating term $\Gamma_{3,n}$ is the same in both cases. This is consistent with the fact that both counts are driven by the same quartic system~\eqref{abc}.}

\section{\texorpdfstring{\nv{The differential spectrum of the power function $F$ over $\gf_{3^n}$: PN and APN \nv{behavior}}}{The differential spectrum of the power function F over a ternary finite field: PN and APN behavior}}\label{D}
	
	In this section, we shall focus on studying the differential spectrum of the power function $F(x)=x^{d}$ over $\gf_{3^n}$, where $d=\frac{3^{n+1}-1}{8}$ when $n\equiv 3 \pmod 4$ and $d=\frac{3^{n+1}-1}{8}+\frac{3^n-1}{2}$ when $n\equiv 1 \pmod 4$. Recall that $\delta_F(1,b)=\#\{x\in\gf_{3^n}:F(x+1)-F(x)=b\}$. We first investigate the value of $\delta_F(1,1)$. \nv{Our approach is the one outlined in the Introduction: the upper bound $\Delta_F\le2$ of \cite{DOB2003} restricts the spectrum to the three unknowns $\omega_0,\omega_1,\omega_2$; the two identities \eqref{omegaiomega} provide two linear relations; and the third relation comes from Lemma~\ref{identicalequation}, once $N_4$ has been computed. The value $\delta_F(1,1)$, determined first, is needed to count the solutions of \eqref{eqnsystem1} with exactly one zero coordinate.} 

\begin{lemma}\label{delta1}Keep the notation introduced before. The equation $(x+1)^d-x^d=1$ has only one solution $x=0$ in $\gf_{3^n}$, so $\delta_F(1,1)=1$.
\end{lemma}
\begin{proof}
	We consider the equation
	\begin{equation}\label{eqndelta1}
		(x+1)^d-x^d=1.
	\end{equation}
	It is easy to see that $x=0$ is a solution of (\ref{eqndelta1}) and $x=-1$ is not a solution of (\ref{eqndelta1}) since $d$ is even. For $x\ne0,-1$, we consider the following four cases.
	
	\emph{Case 1}. $(\chi(x+1),\chi(x))=(1,1)$. Let $x+1=u^4$ and $x=v^4$ for some $u,v\in\gf_{3^n}^*$ with $\chi(u)=\chi(v)=1$. Since $\chi(-1)=-1$ and $\gcd(4,3^n-1)=2$, such $u$ and $v$ exist \nv{and are unique}. We have $u^4-v^4=1$. Moreover, since $4d\equiv \frac{3^n-1}{2}+1\pmod{(3^n-1)}$,  (\ref{eqndelta1}) becomes $u^{4d}-v^{4d}=\chi(u)u-\chi(v)v=u-v=1$. We obtain $(v+1)^4-v^4=1$ and this equation has a unique solution $v=0$, which is a contradiction. Hence (\ref{eqndelta1}) has no solution in this case.
	
	\emph{Case 2}. $(\chi(x+1),\chi(x))=(1,-1)$. Let $x+1=u^4$ and $x=-v^4$ for some $u,v\in\gf_{3^n}^*$ with $\chi(u)=\chi(v)=1$. Then $u^4+v^4=1$ and (\ref{eqndelta1}) becomes $u-v=1$. We obtain  $(v+1)^4+v^4=1$, and then $(v-1)^4=1$. We obtain $(v-1)^2=1$ since $-1$ is a nonsquare element. Then $v=0$ or $v=-1$, which contradicts $\chi(v)=1$. Hence (\ref{eqndelta1}) has no solution in this case.
	
	\emph{Case 3}. $(\chi(x+1),\chi(x))=(-1,1)$. Let $x+1=-u^4$ and $x=v^4$ for some $u,v\in\gf_{3^n}^*$ with $\chi(u)=\chi(v)=1$. Then $u^4+v^4=-1$ and (\ref{eqndelta1}) becomes $u-v=1$. We obtain $(v+1)^4+v^4=-1$, and then $(v-1)^4=0$. Consequently, $v=1$ and then $u=v+1=-1$, which is a contradiction. Hence (\ref{eqndelta1}) has no solution in this case.
	
	\emph{Case 4}. $(\chi(x+1),\chi(x))=(-1,-1)$. Let $x+1=-u^4$ and $x=-v^4$ for some $u,v\in\gf_{3^n}^*$ with $\chi(u)=\chi(v)=1$. Then $u^4-v^4=-1$ and (\ref{eqndelta1}) becomes $u-v=1$. We obtain $(v+1)^4-v^4=-1$ and this equation has a unique solution $v=-1$, which is a contradiction. Hence (\ref{eqndelta1}) has no solution in this case.
	
Thus $x=0$ is the unique solution of \eqref{eqndelta1}, so $\delta_F(1,1)=1$.
\end{proof}
	
Recall that $N_{4}$ denotes the
number of solutions $(x_{1},x_{2},x_{3},x_{4})\in (\gf_{3^n})^{4}$ of the equation system
\begin{equation}\label{eqnsystem1}
	\Bigg\{ \begin{array}{ll}
		{x_1} - {x_2} + {x_3} - {x_4} &= 0\\
		x_1^d - x_2^d + x_3^d - x_4^d &= 0.
	\end{array}
\end{equation}	
To determine the differential spectrum of $F$, it remains to calculate $N_4$. In the following theorem, we determine the value of $N_4$.
	
	\begin{theorem}\label{N_4value}
	 We have \[{N_4}=1+\frac{1}{2}(5\cdot3^{n}+2\Gamma_{3,n}-5)(3^n-1),\] 
		where $\Gamma_{3,n}$ is determined in Theorem \ref{gamma3n}.
	\end{theorem}
	\begin{proof}
		For a solution $ (x_1,x_2,x_3,x_4) $ of (\ref{eqnsystem1}), \nv{we first consider the solutions having at least one zero coordinate}. It is easy to see that $ (0,0,0,0) $ is a solution of  (\ref{eqnsystem1}), and  (\ref{eqnsystem1}) has no solution containing exactly three zeros. If there are  exactly two zeros in  $ (x_1,x_2,x_3,x_4) $,  one \nv{checks} that $(0,0,x_0,x_0)$, $(x_0,0,0,x_0)$, $(x_0,x_0,0,0)$, $(0,x_0,x_0,0)$ are solutions of (\ref{eqnsystem1}), where $x_0\in\gf_{{3^n}}^*$. We conclude that (\ref{eqnsystem1}) has $ 4(3^n-1) $ solutions containing exactly two zeros. We  assume now that there is exactly one zero in $ (x_1,x_2,x_3,x_4) $. \nv{The system \eqref{eqnsystem1} is invariant under the permutations $(x_1,x_2,x_3,x_4)\mapsto(x_3,x_4,x_1,x_2)$ and $(x_1,x_2,x_3,x_4)\mapsto(x_2,x_1,x_4,x_3)$ (the latter changes both equations into their opposites), which act transitively on the four positions. Hence each position of the zero gives the same number of solutions, and} we  can assume that $x_4=0$, then $x_1,x_2,x_3\neq 0$ and they satisfy  the following system
		\begin{equation}\label{equ3}
			\left\{ \begin{array}{ll}
				{x_1} - {x_2} + {x_3} &= 0\\
				{x^d_1} - {x^d_2} + {x^d_3} &= 0
			\end{array}\right.
		\end{equation}
		Let $ y_i=\frac{x_i}{x_3} $ for $ i=1,2 $. Thus, we  have $ y_1-y_2+1=0 $ and $ {y^d_1}-{y^d_2}+1=0 $ with $ y_1,y_2 \ne 0 $. Then $ y_2=y_1+1 $ and $ (y_1+1)^d-y^d_1=1 $. By Lemma \ref{delta1}, we know that the equation $ (y_1+1)^d-y^d_1=1 $ has only one solution $y_1=0$, which is a contradiction. Hence \eqref{eqnsystem1} has no solution containing exactly one zero. We conclude that  (\ref{eqnsystem1}) has $ 1+4(3^n-1) $ solutions containing zeros. 
		
		Next we consider $ x_i \ne 0 $ for $ 1 \le i \le 4 $. Let $ y_i=\frac{x_i}{x_4} $ for $ i=1,2,3 $. We have
		\begin{equation}\label{n4value}
			\left\{ \begin{array}{ll}
				{y_1} - {y_2} + {y_3} - 1 &= 0\\
				{y^d_1} - {y^d_2} + {y^d_3} - 1 &= 0
			\end{array} \right.
		\end{equation}
		Denote by $n_4$ the number of solutions  $(y_1,y_2,y_3)\in(\gf_{3^n}^*)^3$ of (\ref{n4value}). By Theorem \ref{n_4value},  the value of $n_4$ is given. Then
		$N_{4}=1+4(3^n-1)+n_4(3^n-1)$.
	\end{proof}
	
We are now in a position to determine the differential spectrum of $F$, which is one of the main results of the article.
	
	\begin{theorem}\label{differential spectrum}
		Let $F(x)=x^{d}$ be the power function over $\gf_{3^{n}}$, where $n$ is a positive odd integer, $d=\frac{3^{n+1}-1}{8}$ when $n\equiv 3 \pmod 4$ and $d=\frac{3^{n+1}-1}{8}+\frac{3^n-1}{2}$ when $n\equiv 1 \pmod 4$. Then the differential spectrum of $F$ is given by
		\begin{align*}
			DS_{F}=[\omega_{0}&=\frac{1}{4}(3^n+2\Gamma_{3,n}-7),\\
			\omega_{1}&=\frac{1}{2}(3^n-2\Gamma_{3,n}+7),\\
			\omega_{2}&=\frac{1}{4}(3^n+2\Gamma_{3,n}-7)],
		\end{align*}
		where $\Gamma_{3,n}$ is determined in Theorem \ref{gamma3n}. 	In particular, $F$ is PN for $n=1$ or $3$ \nv{(see Remark~\ref{rem:small-n})}, and APN for $n\ge5$.
	\end{theorem}
	\begin{proof}By \cite[Theorem~2.2]{DOB2003}, the differential uniformity of $F$
		is at most $2$. Thus $\delta_F(1,b)\in\{0,1,2\}$ for every
		$b\in\gf_{3^n}$.
	By \eqref{i^2omega} and Theorem \ref{N_4value},  the elements $\omega_{i}$ ($i\in \{0, 1, 2\}$) in the differential spectrum  of $F$ satisfy the following constraint
		\begin{equation}\label{i2omegavalue}
			\sum_{i=0}^{2}i^{2}\omega_{i}=\frac{1}{2}(3^{n+1}+2\Gamma_{3,n}-7).
		\end{equation}
		By \eqref{omegaiomega} and \eqref{i2omegavalue}, $\omega_{0}, \omega_{1}$ and $\omega_{2}$ satisfy 
		\begin{equation*}
			\left\{\begin{array}{ll}
				\omega_{0}+\omega_{1}+\omega_{2}&=3^n\\
				\omega_{1}+2\omega_{2}&=3^{n}\\
				\omega_{1}+4\omega_{2}&=\frac{1}{2}(3^{n+1}+2\Gamma_{3,n}-7).
			\end{array}\right.
		\end{equation*}
			
		By solving the above equation system, the differential spectrum of $F$ follows. 
		
		For $n=1$ and $n=3$, Theorem~\ref{gamma3n} gives
		$\Gamma_{3,1}=2$ and $\Gamma_{3,3}=-10$, respectively.
		In both cases, $\omega_2=0$ and $\omega_1=3^n$, so $F$ is PN.	For $n\ge5$, Theorem~\ref{bound} gives
		$|\Gamma_{3,n}|\le 2\cdot 3^{n/2}$. Hence
		\[
		\omega_2
		=\frac{3^n+2\Gamma_{3,n}-7}{4}
		\ge \frac{3^n-4\cdot 3^{n/2}-7}{4}
		>0.
		\]
		This gives $\Delta_F=2$.	Thus $F$ is APN for $n\ge5$.
	\end{proof}
\nv{Three features of this spectrum deserve a comment. First, the symmetry $\omega_0=\omega_2$ is forced by the two linear identities \eqref{omegaiomega} as soon as $\Delta_F\le2$, since subtracting them gives $\omega_0=\omega_2$; the whole information is therefore contained in the single number $\omega_2$, that is, in $\Gamma_{3,n}$. Second, $F$ is not a permutation, since $d$ is even; the PN property for $n=1,3$ and the APN property for $n\ge5$ are thus properties of the derivatives $x\mapsto F(x+a)-F(x)$, which are permutations for $n=1,3$ and two-to-one on a set of exactly $2\omega_2$ points for $n\ge5$. Finally, since $3^n\equiv3\pmod 4$, the integrality of $\omega_2$ amounts to $\Gamma_{3,n}$ being even, which also follows from the recurrence of Section~\ref{A}, because $\Gamma_{3,n+2}\equiv\Gamma_{3,n}\pmod 2$ and $\Gamma_{3,1}=2$.}

Below, we give the differential spectra of $F$ for $n=5,7,9$.

\begin{example}
	We first evaluate $\Gamma_{3,n}$ using Theorem~\ref{gamma3n}
	and then use Theorem~\ref{differential spectrum} to obtain the
	following differential spectra.
	
	\begin{itemize}
		\item For $n=5$, we have $\Gamma_{3,5}=2$. The power function
		$F(x)=x^{212}$ over $\gf_{3^5}$ has differential spectrum
		\[
		DS_F=[\omega_0=60,\ \omega_1=123,\ \omega_2=60].
		\]
		
		\item For $n=7$, we have $\Gamma_{3,7}=86$. The power function
		$F(x)=x^{820}$ over $\gf_{3^7}$ has differential spectrum
		\[
		DS_F=[\omega_0=588,\ \omega_1=1011,\ \omega_2=588].
		\]
		
		\item For $n=9$, we have $\Gamma_{3,9}=-190$. The power function
		$F(x)=x^{17222}$ over $\gf_{3^9}$ has differential spectrum
		\[
		DS_F=[\omega_0=4824,\ \omega_1=10035,\ \omega_2=4824].
		\]
	\end{itemize}
	
In all three cases, the differential spectra coincide with those obtained by direct computation in Magma.
\end{example}

\section{\texorpdfstring{A new class of ternary power permutations with differential uniformity $4$\nv{: differential spectrum}}{A new class of ternary power permutations with differential uniformity 4: differential spectrum}}\label{E}

It is natural to consider the differential properties of $x^{d'}$ over $\gf_{3^n}$, where $n$ is odd and

\begin{eqnarray*}
	d'=d+\frac{3^n-1}{2}\equiv\left\{
	\begin{array}{lllll}
		\frac{3^{n+1}-1}{8}+\frac{3^n-1}{2}, \ & \ \mathrm{if}~n\equiv 3 \pmod 4, \\
	\frac{3^{n+1}-1}{8},  \ & \ \mathrm{if}~n\equiv 1 \pmod 4.
	\end{array} \right.\ \
\end{eqnarray*}
Here the congruence is modulo $3^n-1$. \nv{The multiplicative inverse of $d'$ in $\mathbb{Z}_{3^n-1}$ is $e=\frac{3^n+7}{2}$; in particular, $\gcd(d',3^n-1)=\gcd(e,3^n-1)=1$ and $f(x)=x^e$ is a permutation of $\gf_{3^n}$. Indeed, we have $2e=3^n+7\equiv8\pmod{3^n-1}$ and, in both cases, $8d'\equiv3^{n+1}-1\equiv2\pmod{3^n-1}$. Hence $16ed'=(2e)(8d')\equiv16\pmod{3^n-1}$, so that $\frac{3^n-1}{2}$ divides $8(ed'-1)$. Since $\frac{3^n-1}{2}$ is odd, it divides $ed'-1$, that is, $ed'\equiv1$ or $ed'\equiv1+\frac{3^n-1}{2}\pmod{3^n-1}$. As $e$ and $d'$ are both odd (Remark~\ref{rem:d-dprime}), $ed'$ is odd, whereas $1+\frac{3^n-1}{2}$ is even; therefore $ed'\equiv1\pmod{3^n-1}$.} 
In this section, we shall focus on studying the differential properties of the power function $f(x)=x^{e}$ over $\gf_{3^n}$, where $e=\frac{3^{n}+7}{2}$. \nv{Recall that, for a permutation $f$ of $\gf_q$, one has $\delta_{f^{-1}}(a,b)=\delta_f(b,a)$, so that the difference distribution table of $f^{-1}$ is the transpose of that of $f$. For a power permutation, $\delta_{f^{-1}}(1,b)=\delta_f(b,1)=\delta_f\bigl(1,b^{-e}\bigr)$ for $b\ne0$, and both rows vanish at $b=0$; hence $f$ and $f^{-1}$ have the \emph{same} differential spectrum. Consequently, every result below on $f(x)=x^e$ applies verbatim to $x^{d'}$, and the passage from $d$ to $d'=d+\frac{3^n-1}{2}$, which multiplies $x^d$ by $\chi(x)$, changes the differential \nv{behavior} substantially: from PN or APN for $x^d$ to differential uniformity $3$ or $4$ for $x^{d'}$.} 

Recall that $\delta_f(1,b)=\#\{x\in\gf_{3^n}:f(x+1)-f(x)=b\}$. In the following theorem, we study the properties of $\delta_f(1,b)$ and show that the differential uniformity of $f$ is at most four.

\begin{theorem}\label{delta1new} For $b\in\gf_{3^n}$, we have \\
(i) $\delta_f(1,b)$ is even when $b\neq 1$,\\
(ii) $\delta_f(1,b)\leq 4$,\\
(iii) $\delta_f(1,1)=3$.
\end{theorem}
\begin{proof} For any $b\in\gf_{3^n}$, we consider the differential equation
	\begin{equation}\label{eqnnew}
		(x+1)^e-x^e=b.
	\end{equation}
Since $e$ is odd, \nv{one checks} that the solutions of (\ref{eqnnew}) come in pairs, namely, $x$ is a solution of (\ref{eqnnew}) if and only if $-x-1$ is a solution of (\ref{eqnnew}). When $x=-x-1$, i.e., $x=1$, the corresponding value of $b$ is $1$. Then $\delta_f(1,b)$ is an even number except for $b=1$. The first statement is proved.

	It is easy to see that $x=0$ and $x=-1$ are solutions of (\ref{eqnnew}) when $b=1$. For $x\neq 0, -1$,
	we discuss (\ref{eqnnew}) in the following four cases.
	
	\emph{Case 1}. $(\chi(x+1),\chi(x))=(1,1)$. Since $e=\frac{3^n-1}{2}+4$, (\ref{eqnnew}) becomes $(x+1)^4-x^4=b$. Note that $x^4$ is a PN function, then (\ref{eqnnew}) has at most one solution in this case.
	
	\emph{Case 2}. $(\chi(x+1),\chi(x))=(-1,-1)$. (\ref{eqnnew})  becomes $(x+1)^4-x^4=-b$. Similar to Case 1, (\ref{eqnnew}) has at most one solution in this case.
	
	\emph{Case 3}. $(\chi(x+1),\chi(x))=(1,-1)$. (\ref{eqnnew}) becomes $(x+1)^4+x^4=b$, then we obtain $(x-1)^4=-b-1$. We conclude that (\ref{eqnnew}) has at most two solutions in this case since $\gcd(4,3^n-1)=2$.
	
	\emph{Case 4}. $(\chi(x+1),\chi(x))=(-1,1)$. (\ref{eqnnew}) becomes $(x+1)^4+x^4=-b$, then we obtain $(x-1)^4=b-1$. Similar to Case 3, we conclude that (\ref{eqnnew}) has at most two solutions in this case.
	
	In the following, we prove that (\ref{eqnnew}) cannot have solutions in Cases 3 and 4 simultaneously. Otherwise, if $x_3$ and $x_4$ are solutions of (\ref{eqnnew}) in Case 3 and Case 4 respectively, then $(x_3+1)^4+x^4_3=b$ with $\chi(x_3+1)=1$, $\chi(x_3)=-1$ and   $(x_4+1)^4+x^4_4=-b$ with $\chi(x_4+1)=-1$, $\chi(x_4)=1$. Moreover, 
	\[(x_3+1)^4+x^4_3+(x_4+1)^4+x^4_4=0\nv{.}\]
	\nv{Since, in characteristic~$3$,
	\[
	(x_3+1)^4+x^4_3+(x_4+1)^4+x^4_4=-\Bigl[(x_3^2+x_3+x^2_4+x_4+1)^2+x_3(x_3+1)x_4(x_4+1)\Bigr],
	\]
	this equation} can be rewritten as
	\[(x_3^2+x_3+x^2_4+x_4+1)^2=-x_3(x_3+1)x_4(x_4+1).\]
	Since $\chi(x_3(x_3+1))=\chi(x_4(x_4+1))=-1$ and $\chi(-1)=-1$,
	the right-hand side is a nonsquare, contradicting the fact that
	the left-hand side is a square. \nv{Hence} $\delta_f(1,b)\leq 4$ when $b\neq 1$.
	
When $b=1$, \nv{we show} that (\ref{eqnnew}) has no solutions in Cases 1, 2, 3 and has one solution $x=1$ in Case 4. \nv{Recall that $(x+1)^4=x^4+x^3+x+1$ in characteristic~$3$. In Case~1, the equation $(x+1)^4-x^4=1$ gives $x(x^2+1)=0$, i.e., $x=0$, which is excluded. In Case~2, the equation $(x+1)^4-x^4=-1$ gives $x^3+x=1$; the $\gf_3$-linear map $x\mapsto x^3+x$ is bijective, since $x^2=-1$ has no solution, and $x=-1$ satisfies $x^3+x=-2=1$, so the unique solution is $x=-1$, which is excluded. In Case~3, $(x-1)^4=-2=1$ gives $(x-1)^2=1$, i.e., $x\in\{0,-1\}$, which are excluded. In Case~4, $(x-1)^4=0$ gives $x=1$, and indeed $\chi(1+1)=\chi(-1)=-1$ and $\chi(1)=1$.} Then $\delta_f(1,1)=3$, and the solutions of $(x+1)^e-x^e=1$ are $x=-1,0,1$.
\end{proof}

\nv{The structure of the row $\delta_f(1,\cdot)$ is thus governed by the involution $x\mapsto -x-1$, which exchanges the solutions of \eqref{eqnnew}; its unique fixed point $x=1$ is responsible for the single odd entry $\delta_f(1,1)=3$.} By Theorem \ref{delta1new} and the definition of the differential spectrum, one can immediately deduce the values of $\omega_1$ and $\omega_3$ in the following corollary.
\begin{corollary}\label{cor}
	We have $\omega_1=0$ and $\omega_3=1$.
\end{corollary}

To determine the differential spectrum of $f$, by Lemma \ref{identicalequation}, it remains to calculate $\tilde{N}_4$, which denotes the number of solutions $(x_{1},x_{2},x_{3},x_{4})\in (\gf_{3^n})^{4}$ of the equation system 	\begin{equation}\label{eqnsystemnew}
	\Bigg\{ \begin{array}{ll}
		{x_1} - {x_2} + {x_3} - {x_4} &= 0\\
		x_1^e - x_2^e + x_3^e - x_4^e &= 0.
	\end{array}
\end{equation}
In the following theorem, we determine the value of $\tilde{N}_4$.

\begin{theorem}\label{N4new}
	We have \[{\tilde{N}_4}=1+\frac{1}{2}(7\cdot3^{n}+2\Gamma_{3,n}+1)(3^n-1),\] 
	where $\Gamma_{3,n}$ is determined in Theorem \ref{gamma3n}.
\end{theorem}
\begin{proof}
	For a solution $ (x_1,x_2,x_3,x_4) $ of (\ref{eqnsystemnew}), \nv{we first consider the solutions having at least one zero coordinate}. It is easy to see that $ (0,0,0,0) $ is a solution of  (\ref{eqnsystemnew}), and  (\ref{eqnsystemnew}) has no solution containing exactly three zeros. If there are  exactly two zeros in  $ (x_1,x_2,x_3,x_4) $,  one \nv{checks} that $(0,0,x_0,x_0)$, $(0, x_0, 0, -x_0)$, $(0, x_0,x_0, 0)$, $(x_0, 0, 0, x_0)$, $(x_0, 0, -x_0, 0)$ and $(x_0, x_0, 0, 0)$ are solutions of (\ref{eqnsystemnew}), where $x_0\in\gf_{3^n}^*$. We conclude that (\ref{eqnsystemnew}) has $ 6(3^n-1) $ solutions containing exactly two zeros. We  assume now that there is exactly one zero in $ (x_1,x_2,x_3,x_4) $. \nv{As in the proof of Theorem~\ref{N_4value}, the symmetries $(x_1,x_2,x_3,x_4)\mapsto(x_3,x_4,x_1,x_2)$ and $(x_1,x_2,x_3,x_4)\mapsto(x_2,x_1,x_4,x_3)$ of \eqref{eqnsystemnew} allow us to} assume that $x_4=0$, then $x_1,x_2,x_3\neq 0$ and they satisfy  the following system
	\begin{equation*}\label{eqnN3new}
		\left\{ \begin{array}{ll}
			{x_1} - {x_2} + {x_3} &= 0\\
			{x^e_1} - {x^e_2} + {x^e_3} &= 0.
		\end{array}\right.
	\end{equation*}
	Let $ y_i=\frac{x_i}{x_3} $ for $ i=1,2 $, we  have 
	\begin{equation}\label{eqnn3new}
		\left\{ \begin{array}{ll}
			{y_1} - {y_2} + 1 &= 0\\
			{y^e_1} - {y^e_2} + 1 &= 0,
		\end{array}\right.
	\end{equation}
	where $ y_1,y_2 \ne 0 $. Then $ y_2=y_1+1 $ and $ (y_1+1)^e-y^e_1=1 $. By Theorem \ref{delta1new}, we know that the equation $ (y_1+1)^e-y^e_1=1 $ has three solutions $y_1=-1,0,1$. $(y_1,y_2)=(1,-1)$ is the only solution of (\ref{eqnn3new}) since $y_1,y_2\neq 0$. \nv{Hence} \eqref{eqnsystemnew} has $4(3^n-1)$ solutions containing exactly one zero. We conclude that  (\ref{eqnsystemnew}) has $ 1+10(3^n-1) $ solutions containing zeros. 
	
	Next we consider $ x_i \ne 0 $ for $ 1 \le i \le 4 $. Let $ y_i=\frac{x_i}{x_4} $ for $ i=1,2,3 $. We have
	\begin{equation}\label{n4valuenew}
		\left\{ \begin{array}{ll}
			{y_1} - {y_2} + {y_3} - 1 &= 0\\
			{y^e_1} - {y^e_2} + {y^e_3} - 1 &= 0.
		\end{array} \right.
	\end{equation}
	By Theorem~\ref{n4new}, \eqref{n4valuenew} has
	$\frac{1}{2}(7\cdot 3^n+2\Gamma_{3,n}-19)$ solutions in $(\gf_{3^n}^*)^3$.
	Each such solution gives one solution of \eqref{eqnsystemnew}
	for each $x_4\in\gf_{3^n}^*$.
	Adding the solutions containing at least one zero, we obtain
\begin{align*}
	\tilde N_4
	&=1+10(3^n-1)
	+\frac{1}{2}\bigl(7\cdot 3^n+2\Gamma_{3,n}-19\bigr)(3^n-1)\\
	&=1+\frac{1}{2}\bigl(7\cdot 3^n+2\Gamma_{3,n}+1\bigr)(3^n-1).
\end{align*}
\end{proof}

We now determine the differential spectrum of $f$ and deduce its
differential uniformity.

\begin{theorem}\label{dsnew}
	Let $f(x)=x^{e}$ be the power function over $\gf_{3^{n}}$, where $n$ is a \nv{positive} odd integer and $e=\frac{3^n+7}{2}$. Then $f$ is a power permutation with the differential spectrum
	\begin{align*}
		DS_{f}=[\omega_{0}&=\frac{1}{16}(3^{n+2}+2\Gamma_{3,n}+1),\\
		\omega_{1}&=0,\\
		\omega_{2}&=\frac{1}{8}(3^{n+1}-2\Gamma_{3,n}-5),\\
		\omega_{3}&=1,\\
		\omega_{4}&=\frac{1}{16}(3^n+2\Gamma_{3,n}-7)],
	\end{align*}
	where $\Gamma_{3,n}$ is determined in Theorem \ref{gamma3n}. Moreover, when $n=1$ and $n=3$, $f$ is differentially $3$-uniform \nv{(see Remark~\ref{rem:small-n})}. The differential uniformity of $f$ is $4$ when $n\geq 5$.
\end{theorem}
\begin{proof}By Theorem~\ref{delta1new}, we have $\Delta_f\le4$.
	Hence \eqref{i^2omega} and Theorem~\ref{N4new} give
	\[
	\sum_{i=0}^{4}i^2\omega_i
	=\frac{1}{2}\bigl(5\cdot 3^n+2\Gamma_{3,n}-1\bigr).
	\]
Using \eqref{omegaiomega}, Corollary~\ref{cor} and  the identity above, we obtain
	\begin{equation*}
		\left\{\begin{array}{ll}
			\omega_{0}+\omega_{2}+\omega_{4}&=3^n-1\\
			2\omega_{2}+4\omega_{4}&=3^{n}-3\\
			4\omega_{2}+16\omega_{4}&=\frac{1}{2}(5\cdot3^{n}+2\Gamma_{3,n}-19).
		\end{array}\right.
	\end{equation*}

Solving the above system gives the differential spectrum of $f$.	By Theorem~\ref{bound}, we have $\omega_4>0$ for $n\ge5$.
	For $n=1,3$, substituting $\Gamma_{3,1}=2$ and $\Gamma_{3,3}=-10$,
	respectively, gives $\omega_4=0$.

\end{proof}
\nv{Comparing Theorems~\ref{differential spectrum} and~\ref{dsnew}, one observes the striking relation
\[
\omega_4(f)=\frac{1}{16}\bigl(3^n+2\Gamma_{3,n}-7\bigr)=\frac14\,\omega_2(F),
\]
which reflects the common origin of both spectra in the quartic system~\eqref{abc}. Moreover, by the discussion at the beginning of this section, the power permutation $x^{d'}$, $d'=d+\frac{3^n-1}{2}$, has the same differential spectrum as $f$; in particular, it is differentially $3$-uniform for $n=1,3$ and differentially $4$-uniform for $n\ge5$.}

Below, we give the differential spectra of $f$ for $n=3,5,7$.

\begin{example}
	We first evaluate $\Gamma_{3,n}$ using Theorem~\ref{gamma3n}
	and then use Theorem~\ref{dsnew} to obtain the following
	differential spectra.
	
	\begin{itemize}
		\item For $n=3$, we have $\Gamma_{3,3}=-10$. The power permutation
		$f(x)=x^{17}$ over $\gf_{3^3}$ has differential spectrum
		\[
		DS_f=[\omega_0=14,\ \omega_1=0,\ \omega_2=12,\ \omega_3=1].
		\]
		
		\item For $n=5$, we have $\Gamma_{3,5}=2$. The power permutation
		$f(x)=x^{125}$ over $\gf_{3^5}$ has differential spectrum
		\[
		DS_f=[\omega_0=137,\ \omega_1=0,\ \omega_2=90,\ \omega_3=1,\
		\omega_4=15].
		\]
		
		\item For $n=7$, we have $\Gamma_{3,7}=86$. The power permutation
		$f(x)=x^{1097}$ over $\gf_{3^7}$ has differential spectrum
		\[
		DS_f=[\omega_0=1241,\ \omega_1=0,\ \omega_2=798,\ \omega_3=1,\
		\omega_4=147].
		\]
	\end{itemize}
	
	In all three cases, the differential spectra coincide with those
	obtained by direct computation in Magma.
\end{example}

\nv{We now make precise the CCZ-inequivalence claimed in the Introduction. Recall that two power functions $x^a$ and $x^b$ over $\gf_{3^n}$ are \emph{cyclotomic equivalent} if $b\equiv3^ia\pmod{3^n-1}$ for some $i$, or if $b\equiv 3^ia^{-1}\pmod{3^n-1}$ for some $i$ when $\gcd(a,3^n-1)=1$. By Dempwolff's criterion \cite[Theorem~1.1]{D18}, with the correction in \cite{D22}, CCZ-equivalent power functions are cyclotomic equivalent. Since the differential uniformity is a CCZ-invariant, only power permutations of differential uniformity $4$ need to be compared with $f$ for $n\ge5$. We treat below the known families of ternary differentially $4$-uniform power permutations for odd $n$ \cite{Dobbertin2001,Jiang2022Boomerang}, Felke's family \cite{Felke2020} (whose differential uniformity is $3$ or $4$), and the inverse function, which is relevant for $n=3$.

\begin{proposition}\label{prop:CCZ}
Let $n\ge5$ be an odd integer and $e=\frac{3^n+7}{2}$. Then $x^e$ is not cyclotomic equivalent, hence not CCZ-equivalent, to $x^a$ for any of the following exponents:
\begin{enumerate}
\item[(a)] $a=3^n-2$ (the inverse function);
\item[(b)] $a=2\cdot3^{\frac{n-1}{2}}+1$ \cite{Dobbertin2001};
\item[(c)] $a=\frac{3^n+3}{2}$ \cite{Jiang2022Boomerang};
\item[(d)] $a=\frac{3^n-1}{2}+3^{\frac{n+1}{2}}+1$ \cite{Felke2020}.
\end{enumerate}
\end{proposition}

\begin{proof}
Put $m=3^n-1$ and $h=\frac m2$, which is odd. For every integer $u$, we have $uh\equiv h\pmod m$ if $u$ is odd and $uh\equiv0\pmod m$ if $u$ is even. Since $e=h+4$, we get $3^ie\equiv h+4\cdot3^i\pmod m$. Moreover, since $e^{-1}\equiv d'$, the exponent $a$ lies in the cyclotomic class of $e^{-1}$ if and only if $ae\equiv3^j\pmod m$ for some $j$. We shall use repeatedly that $3^j\le3^{n-1}<h$ for $0\le j\le n-1$. Hence it suffices to show that, for $0\le i,j\le n-1$, neither $a\equiv h+4\cdot3^i$ nor $ae\equiv3^j\pmod m$ holds.

(a) Since $0<h+4\cdot3^i+1<2m$, the congruence $h+4\cdot3^i\equiv-1$ means $4\cdot3^i+1=h$, i.e., $8\cdot3^i+3=3^n$. This is impossible for $i=0$; for $i\ge1$ it gives $8\cdot3^{i-1}+1=3^{n-1}$, which forces $i=1$ and $n=3$. Next, $ae\equiv-e$, and $-e\equiv3^j$ means $h+4+3^j=m$, i.e., $2\cdot3^j+9=3^n$, which forces $j=2$ and $n=3$.

(b) Put $k=\frac{n-1}{2}\ge2$; note that $2\cdot3^k+1<h$. If $4\cdot3^i<h$, then $h<h+4\cdot3^i<m$, so $h+4\cdot3^i\not\equiv2\cdot3^k+1$. If $4\cdot3^i\ge h$, then $i\ge1$ and $h+4\cdot3^i\equiv4\cdot3^i-h$, with $0<4\cdot3^i-h<m$; the equality $4\cdot3^i-h=2\cdot3^k+1$ is equivalent to $8\cdot3^i-3^n=4\cdot3^k+1$, which is impossible modulo $3$. Next, since $a$ is odd, $ae=a(h+4)\equiv h+8\cdot3^k+4\pmod m$, and $8\cdot3^k+4<h$ for $n\ge5$. Hence $ae\bmod m$ lies strictly between $h$ and $m$, so it is not a power of $3$.

(c) Here $a=h+2$. The congruence $h+4\cdot3^i\equiv h+2$ means $4\cdot3^i-2\equiv0\pmod m$ with $0<4\cdot3^i-2<2m$, i.e., $4\cdot3^i=3^n+1$, which is impossible for $n\ge2$. Next, $ae=(h+2)(h+4)=h^2+6h+8\equiv h+8\pmod m$, and $h<h+8<m$, so $ae\bmod m$ is not a power of $3$.

(d) Put $k'=\frac{n+1}{2}$ and $s=3^{k'}+1$, so that $a=h+s$ with $s$ even. The congruence $h+4\cdot3^i\equiv h+s$ means $4\cdot3^i-s\in\{0,m\}$, since $-m<4\cdot3^i-s<2m$. The equality $4\cdot3^i=3^{k'}+1$ is impossible modulo $3$ for $i\ge1$ and gives $n=1$ for $i=0$. The equality $4\cdot3^i=3^n+3^{k'}=3^{k'}(3^{n-k'}+1)$ forces $i=k'$ by comparing the $3$-adic valuations, and then $3^{n-k'}=3$, i.e., $n=3$. Next, $ae=(h+s)(h+4)=h^2+(s+4)h+4s\equiv h+4\cdot3^{k'}+4\pmod m$, because $s+4$ is even. For $n\ge5$ we have $4\cdot3^{k'}+4<h$, so $ae\bmod m$ lies strictly between $h$ and $m$ and is not a power of $3$.
\end{proof}

For $n=3$, the computations above show that $x^{17}$ is cyclotomic equivalent both to the inverse function and to Felke's exponent, in accordance with Remark~\ref{rem:small-n}.}

	\section{\texorpdfstring{Concluding remarks \nv{and open problems}}{Concluding remarks and open problems}}\label{F}
	
	Let $F(x)=x^d$ be the power function over $\gf_{3^n}$, where $n$ is
	a positive odd integer, $d=\frac{3^{n+1}-1}{8}$ when
	$n\equiv3\pmod{4}$, and
	$d=\frac{3^{n+1}-1}{8}+\frac{3^n-1}{2}$ when $n\equiv1\pmod{4}$.
	Dobbertin et al.~\cite{DOB2003} showed that the differential uniformity
	of $F$ is at most $2$, and Leducq~\cite{L} proved that it is exactly $2$
	for $n\ge5$. In this paper, we use quadratic character sums to determine
	the differential spectrum of $F$ for all positive odd $n$.
	
	We also determine the differential spectrum of the ternary power
	permutation $f(x)=x^{(3^n+7)/2}$. Its differential uniformity is $3$
	for $n=1,3$ and $4$ for $n\ge5$. The methods developed here may be
	useful for counting solutions of other systems of equations,
	determining the differential spectra of other functions, and
	constructing new power permutations with low differential uniformity.

\nv{We conclude with some natural directions for further research.
\begin{itemize}
\item \emph{Other characteristics.} The method relies on the facts that $-1$ is a nonsquare and that $\gcd(4,p^n-1)=2$, which hold whenever $p^n\equiv3\pmod 4$. It would be interesting to extend the analysis to analogous exponents over $\gf_{p^n}$ with $p>3$, where the relevant quartic systems are no longer controlled by a single elliptic curve over $\gf_3$.
\item \emph{Further cryptographic invariants.} For the new power permutation $f(x)=x^{(3^n+7)/2}$, it would be natural to determine its boomerang spectrum, its Walsh spectrum\nv{, its $c$-differential uniformity} and its nonlinearity, which are complementary measures of resistance against boomerang and linear attacks.
\item \emph{Equivalence classes.} Dempwolff's criterion settles CCZ-inequivalence with the known \nv{families of differentially $4$-uniform ternary power permutations} for $n\ge5$ \nv{(Proposition~\ref{prop:CCZ})}; a finer understanding of the CCZ-class of $f$, for instance through invariants computed from its spectrum, remains open.
\item \nv{\emph{Comparison with Felke's family.} Felke~\cite{Felke2020} conjectured that the power permutation $x^{\frac{3^n-1}{2}+3^{(n+1)/2}+1}$ is differentially $4$-uniform for odd $n\ge5$. It would be interesting to know whether the method of Section~\ref{B} also gives its differential spectrum, and more generally to study the exponents $\frac{3^n-1}{2}+3^k+1$ for other values of $k$.}

\end{itemize}}

\bibliographystyle{siamplain}
\bibliography{references}
	
\end{document}